\documentclass[11pt]{article}
\usepackage[T1]{fontenc}
\usepackage{lmodern,microtype}
\usepackage[a4paper,margin=28mm]{geometry}
\usepackage{amsmath,amssymb,amsthm,mathtools}
\usepackage{enumitem,booktabs,array}
\usepackage[hidelinks]{hyperref}
\hypersetup{pdftitle={Categorical complexity of Verma and simple modules in the distinguished category O for gl(m|n)},pdfauthor={Yueqiang Zhao}}
\usepackage{fancyhdr}
\setlist{itemsep=3pt,topsep=5pt}
\newtheorem{theorem}{Theorem}[section]
\newtheorem{proposition}[theorem]{Proposition}
\newtheorem{lemma}[theorem]{Lemma}
\newtheorem{corollary}[theorem]{Corollary}
\theoremstyle{definition}
\theoremstyle{remark}\newtheorem{remark}[theorem]{Remark}
\newcommand{\g}{\mathfrak g}\newcommand{\h}{\mathfrak h}\newcommand{\OO}{\mathcal O}
\newcommand{\Ext}{\operatorname{Ext}}\newcommand{\Hom}{\operatorname{Hom}}
\newcommand{\Res}{\operatorname{Res}}\newcommand{\ch}{\operatorname{ch}}
\newcommand{\atyp}{\operatorname{atyp}}\newcommand{\gl}{\mathfrak{gl}}
\newcommand{\LL}{\mathsf L}\newcommand{\RR}{\mathsf R}
\newcommand{\Z}{\mathbb Z}\newcommand{\C}{\mathbb C}
\title{Categorical complexity of Verma and simple modules\protect\\in the distinguished category $\OO$ for $\gl(m|n)$}
\author{Yueqiang Zhao\\[3pt]
\normalsize School of Mathematics and Statistics, Xinyang Normal University\\
\normalsize Xinyang 464000, China\\
\normalsize \href{mailto:yueqiangzhao@163.com}{\texttt{yueqiangzhao@163.com}}\\
\normalsize ORCID: \href{https://orcid.org/0009-0008-7060-640X}{0009-0008-7060-640X}}
\date{8 December 2026}
\begin{document}
\maketitle
\begin{abstract}
We determine the categorical complexity of Verma modules and their simple
quotients in the BGG category $\mathcal O$ for $\mathfrak{gl}(m|n)$ with
respect to the distinguished Borel. If the highest weight has atypicality
$k$, these complexities are $k$ and $2k$, respectively. This settles a
conjecture of Coulembier and Serganova for integral weights and extends
the formulas to arbitrary complex highest weights. For a fixed simple
module of atypicality $k>0$, we further show that the total dimension
of the degree-$j$ Ext groups from Verma modules is of order $j^{k-1}$
for every sufficiently large $j$, with individual dimensions bounded
uniformly in the source and the degree.
\end{abstract}
\begin{quote}\small
\end{quote}

\section{Introduction and main results}
A Verma module and its simple quotient have the same highest weight.
How does passage to the quotient change the growth of a minimal
projective resolution? We consider the BGG category $\OO$ for
$\g=\gl(m|n)$ over $\C$, with the distinguished Borel and $m,n\geq0$.
For a highest weight $\lambda$, let $k$ be the maximum number of
disjoint pairs of equal entries, one even and one odd, among its
shifted coordinates (the convention is specified in Section~\ref{sec:inputs}).
This is the atypicality of $\lambda$.
Coulembier and Serganova conjectured that for integral $\lambda$ the
complexities of its Verma module $M(\lambda)$ and its simple quotient
$L(\lambda)$ are $k$ and $2k$, respectively
\cite[Conjecture~7.15]{CS}. We prove both formulas for every complex
highest weight, including weights singular for the even Weyl group.

To measure the size of the $j$th term in a minimal projective
resolution of $X$, count its indecomposable summands with multiplicity.
This number is
\begin{equation}\label{eq:p}
 p_j(X)=\sum_\mu\dim_\C\Ext^j_{\OO}(X,L(\mu)),\qquad p_j(X)=0\quad(j<0).
\end{equation}
These sums are finite and polynomially bounded \cite[Proposition~7.3]{CS}.
The categorical complexity $c_{\OO}(X)$ is zero if the resolution
terminates. Otherwise it is the least positive integer $c$ for which
$p_j(X)=O(j^{c-1})$.

We take even morphisms in the consistent-parity component of $\OO$.
For the positive nilpotent subalgebra $\mathfrak n$, write
$c_{\mathfrak n}(L(\lambda))$ for the growth complexity of
$\dim H^j(\mathfrak n,L(\lambda))$, with the same convention for eventual vanishing.

\begin{theorem}[Verma modules]\label{thm:verma-main}
For every highest weight $\lambda$ over $\C$, with no integrality or regularity assumption,
\[
 c_{\OO}(M(\lambda))=\atyp(\lambda).
\]
\end{theorem}

\begin{theorem}[Simple modules]\label{thm:main}
For every complex highest weight $\lambda$ of atypicality $k$,
\[
 c_{\OO}(L(\lambda))=2k.
\]
If $k>0$, then, with
\[
 a_\lambda(j)=\sum_\kappa\dim\Ext^j_{\OO}(M(\kappa),L(\lambda)),
\]
one has $a_\lambda(j)=\Theta_\lambda(j^{k-1})$ for every sufficiently large integer $j$, and $c_{\mathfrak n}(L(\lambda))=k$. Moreover, there is a constant $C_\lambda$ such that
\[
 \dim\Ext^j_{\OO}(M(\kappa),L(\lambda))\leq C_\lambda
 \qquad\text{for all highest weights }\kappa\text{ and }j\geq0.
\]
\end{theorem}

The identity $a_\lambda(j)=\dim H^j(\mathfrak n,L(\lambda))$
relates the column estimate to nilpotent cohomology. The notation
$\Theta_\lambda$ allows positive upper and lower constants depending
on the fixed target.
Since each nonzero summand lies between $1$ and $C_\lambda$,
Theorem~\ref{thm:main} also shows that the number of contributing Verma
sources has order $j^{k-1}$ in every sufficiently large degree for $k>0$.

For integral weights, Coulembier and Serganova proved the Verma upper
bound, with equality for regular weights, and the lower bound $2k$
for finite-dimensional simple modules
\cite[Theorem~7.6 and Propositions~7.13--7.14]{CS}. The general
upper bound of Lai, Nakano and Wilbert for category $\OO$ is the
dimension of the odd part, which here is $2mn$
\cite[Theorem~8.3.1]{LNW}. See also \cite[Section~5.6]{GN}.
When $k=0$, the Verma module and its simple quotient both have finite
projective dimension. We describe the argument for $k>0$.

For a singular integral Verma source, the difficulty is to find enough
simple targets giving nonzero Ext in a controlled range of degrees.
Start with the anti-dominant member of its even Weyl orbit. Keep its
unmatched coordinates and move the $k$ matched pairs above all its
entries to obtain a family of targets. At $q=-1$, the assignments of
the source pairs to the target pairs all contribute with the same sign
to a coefficient in the symmetric quotient of Brundan and Goodwin.
Thus each target receives nonzero Ext from some Verma module in the
source orbit. The orbit member can vary with the target. Twisting
compares their contributions with those of a single Verma module at
the cost of a bounded shift in degree. Counting targets with a given
total displacement yields a lower bound of order $N^{k-1}$ on the
total number of projective summands in a fixed-width window near
degree $N$ (Theorem~\ref{thm:window}).

For a simple module one needs both directions of the standard-to-simple
Ext table. For integral weights, the identity of
\cite[Corollary~3.3 and (3.1)]{CS} gives
\[
 p_j(L(\lambda))=\sum_\kappa\sum_{i+r=j}
 \dim\Ext^i_{\OO}(M(\kappa),L(\lambda))\,p_r(M(\kappa)).
\]
The first factor runs through the column with fixed simple target
$\lambda$; the second is the row with Verma source $\kappa$. For a
fixed integral target, Bruhat order bounds every contributing source label above by the largest
target label. A height estimate then leaves $O_\lambda((1+j)^{k-1})$
possible sources in degree $j$. To control their multiplicities we move low pairs in the source
through vacant labels into a finite interval. The number of terminal
branches is bounded independently of the distances moved. This gives
a uniform bound on each Ext dimension (Theorem~\ref{thm:uniform-coefficient}).
For the lower bound, suppose a source label below every target label occurs
exactly once in each row and the next lower label is vacant. Lowering
that pair by one raises the degree by one and preserves its Ext coefficient.
Thus one nonzero Ext group from a source with $k$ distinct pairs below
every target label suffices for the column lower bound: distributing a
total displacement among these pairs produces at least a constant times
$j^{k-1}$ distinct sources in every sufficiently large degree $j$.

If such a source exists, summing the column through degree
$\lfloor N/4\rfloor$ gives order $N^k$. To combine this with the row
bounds, use a common remote-label threshold above all contributing
sources. The height of a column contribution in degree $i$ differs
from $i$ by a bounded amount; the row height measured from that
threshold includes this column height. Choosing row displacement
$N-2i$ for $i\le N/4$ therefore cancels the dependence on $i$ in the
sum of the two degrees. It retains a row lower bound of order
$N^{k-1}$ and puts all contributions in a common window of bounded
width (Proposition~\ref{prop:synchronized}).
Thus the sum of $p_j(L(\lambda))$ in that window is bounded below
by a positive multiple of $N^{2k-1}$. Conversely, if no such nonzero
source exists, at most $k-1$ pairs can vary arbitrarily far below the
target, and the column loses a power of $j$ (for $k=1$ it is eventually
zero). Theorem~\ref{thm:full-escape} thereby makes the existence of
one such source equivalent to complexity $2k$.

This equivalence permits induction on the number $m+n-2k$ of unmatched
entries. Star steps separate repeated low pairs. If every entry is
matched, this leads to an even-regular target. Directed comparisons
carry the known lower bound from a finite-dimensional simple back to
this target. Otherwise,
extremal translations move the lowest excess of one row over the other
to a vacant label. All entries at that label then lie in the same row,
and deleting them one at a time reduces rank and preserves $k$.
In smaller rank the induction hypothesis supplies a nonzero Ext
group with distinct pairs as low as needed. This group lifts in the
same degree through the highest Levi layer
(Proposition~\ref{lem:top-levi}). The star and translation steps can
only decrease complexity, so this lower bound passes back to the
original target. Section~\ref{subsec:worked-reduction} illustrates the entire reduction
in $\gl(3|2)$. The finite test in Corollary~\ref{cor:packed-test} is
an equivalent nonvanishing criterion, not a computation required
for the induction. Section~\ref{sec:simple-lower} gives a separate direct
proof for anti-dominant targets; the general induction uses instead
the even-regular case of Section~\ref{sec:regular}.

For nonintegral weights the block equivalence of
\cite[Theorem~3.10]{CMW} reduces the calculation to tensor products
of integral factors. Their Ext sequences convolve. Summing the
fixed-width estimates gives the cumulative lower bounds that ensure
additivity of complexity (Sections~\ref{sec:nonintegral}
and~\ref{subsec:all-simple}). Appendix~\ref{sec:certificate} gives
an explicit two-parameter family of Ext polynomials for one singular
$\gl(4|2)$ target. The finite calculation in that appendix is independent
of the proofs of the main theorems.

\begingroup\small\setlength{\parskip}{0pt}
\makeatletter
\renewcommand*{\l@section}[2]{\addvspace{.4em}%
  {\bfseries\@dottedtocline{1}{0em}{1.6em}{#1}{#2}}}
\makeatother
\tableofcontents\endgroup

\section{Notation and preliminaries}\label{sec:inputs}
We use the consistent-parity convention of \cite[Section~2.2]{CS}.
On the integral lattice the parity of the highest line is the sum of
the right diagonal highest-weight coordinates modulo two. The arguments
use integral weights except in the two block reductions to integral
factors.
The distinguished positive roots are $\varepsilon_i-\varepsilon_j$ for $i<j$, $\delta_i-\delta_j$ for $i<j$, and $\varepsilon_i-\delta_j$. Thus
\[
 \g=\g_{-1}\oplus\g_0\oplus\g_1,\qquad
 \g_0=\gl(m)\oplus\gl(n),\qquad\dim\g_{-1}=\dim\g_1=mn.
\]
Let $W=S_m\times S_n$, let $w_0$ be its longest element, and write
\[
 A=mn,\qquad L=\ell(w_0)=\binom m2+\binom n2.
\]
We write the ordered shifted tuple as
$f=(f_1,\ldots,f_m\mid f_{m+1},\ldots,f_{m+n})$, using the bilinear
form with $(\varepsilon_i,\varepsilon_j)=\delta_{ij}$,
$(\delta_i,\delta_j)=-\delta_{ij}$ and $(\varepsilon_i,\delta_j)=0$. The labels of
\cite[(2.4)]{CS} are
\[
 f_i=(\lambda+\delta,\varepsilon_i),\qquad
 f_{m+j}=(\lambda+\delta,\delta_j),\qquad
 \delta=-\sum_{i=1}^m i\varepsilon_i+
            \sum_{j=1}^n(m-j+1)\delta_j.
\]
The even dot action permutes these labels within each row. An anti-dominant
tuple has its left row nondecreasing and its right row nonincreasing.
We write $M(f)$ for the Verma module with shifted tuple $f$.

At each integer $b$, remove as many equal left-right label pairs as possible. The number of removed pairs is $k=\atyp(f)$. Their multiset and the remaining left and right lists will be written
\begin{equation}\label{eq:decomp}
 b_1\leq\cdots\leq b_k,\qquad a=(a_1\leq\cdots\leq a_{m-k}),
 \qquad e=(e_1\geq\cdots\geq e_{n-k}).
\end{equation}
The residual lists form the core. Their supports are disjoint from each other,
but may intersect the paired multiset. For example,
$(2,2,0\mid2,1)$ has one pair at $2$ and residual lists $(0,2)$
and $(1)$.

For an ordered tuple $f$, put
\[
 l_t=\#\{i:f_i=t\},\quad r_t=\#\{j:f_{m+j}=t\},\quad
 a_t=\min(l_t,r_t),\quad\gamma_t=l_t-r_t.
\]
Thus
\begin{equation}\label{eq:invariants}
 k=\sum_ta_t,\qquad\gamma(f)=\sum_t\gamma_te_t,\qquad
 s(f)=\sum_t|\gamma_t|=m+n-2k,
\end{equation}
where $e_t$ are formal basis vectors. We call $\gamma(f)$ the signed core;
its positive and negative multiplicities recover the two residual lists.
We use signed cores as the labels of integral blocks
(see \cite[Section~2.2]{CS}). The paired multiset and the orders within
the two rows can vary inside such a block. A value is pure left (respectively
pure right) if it occurs only on that side. An ordered source retains its coordinate positions; neither row need be sorted. A target is even regular if each row has distinct entries, and is called sharp if $c_{\OO}(L(f))=2\atyp(f)$. We also write
\[
 p_{u,f}(q)=\sum_{d\geq0}\dim\Ext^d_{\OO}(M(u),L(f))q^d.
\]
The notation $a_f$ agrees with $a_\lambda$ when $f$ is the shifted tuple of $\lambda$.

\paragraph{Preliminaries from the literature.}
We abbreviate Coulembier--Serganova \cite{CS} by CS,
Coulembier--Mazorchuk \cite{CM} by CM, Brundan--Goodwin \cite{BG} by BG,
and Brundan--Losev--Webster \cite{BLW} by BLW. References use the numbering
of the versions specified in the bibliography.
\begin{enumerate}
\item \textbf{Ext and Kazhdan--Lusztig conventions.} For integral labels, \cite[(2.9)]{CS} identifies the inverse Kazhdan--Lusztig polynomial with
\[
 p_{f,\nu}(t)=\sum_{j\geq0}\dim\Ext^j_{\OO}(M(f),L(\nu))\,t^j.
\]
For each fixed pair $(f,\nu)$, these standard-to-simple Ext groups agree
with those in a sufficiently large finite alphabet quotient by
\cite[(2.10)]{CS}.
\item \textbf{Degree support and the upper bound.} With
$z=(\tfrac12 I_m,-\tfrac12 I_n)$, \cite[Lemma~3.10]{CS} gives
\begin{equation}\label{eq:height-input}
 \Ext^j(M(\lambda),L(\mu))\ne0
 \quad\Longrightarrow\quad
 \max\{j-L,0\}\leq\mu(z)-\lambda(z)\leq j+A.
\end{equation}
Theorem~7.6 of the same paper gives $c_{\OO}(M(\lambda))\leq\atyp(\lambda)$,
including the typical case $k=0$. For $k\geq1$ the estimate
$p_j(M(\kappa))\leq D_kj^{k-1}$ holds with a constant $D_k$ independent
of the integral source $\kappa$ of atypicality $k$ and of $j\geq1$.
\item \textbf{Twisting and completion.} For an even simple reflection $s$, put
$F=\LL T_s$ and $G=\RR G_s$, where $G_s$ is the right adjoint of $T_s$. The restriction identity \cite[Lemma~5.1 and (5.1)]{CM}, amplitude $[-1,0]$ \cite[Lemma~5.4]{CM}, downward action on Vermas \cite[Lemma~5.7]{CM}, and inverse equivalence \cite[Proposition~5.11]{CM} apply. Every even simple root of our Borel is simple in its full positive system, as required for the Verma formula. Proposition~5.10 identifies $R^1G_s$ with the maximal $s$-finite quotient functor. The proof of Lemma~5.16 explicitly records $\ch G_sV=\ch T_sV$ for a simple $V$.
\item \textbf{Exact translations and ordered flags.} Brundan's translations are exact and biadjoint on $\OO$ \cite[Lemma~4.23]{Br}. Their Verma flags are ordered by dominance, with more dominant factors at the bottom \cite[Lemma~4.24 and Corollary~4.25]{Br}. The local standard sequence in \cite[proof of Lemma~7.9, (7.3)]{CS}
will be used in the vacant-gap form of Lemma~\ref{lem:gap-step}.
\item \textbf{Quantum symmetric quotient.} We use the PBW presentation and dual canonical formula in \cite[Appendix~B, especially Theorem~B.2]{BG}. That appendix allows all $m,n\geq0$; the convention $m\leq n$ in the main $W$-algebra discussion imposes no restriction here. For the standard Borel its labels are the CS labels plus one in both rows: the even shifts are $1-i$ versus $-i$, and the odd scalar-product shifts are $j-m$ versus $j-m-1$. This common translation preserves the core, orbit lengths, and height differences.
\end{enumerate}

In each use of the quotient, choose a sufficiently large finite alphabet
containing the relevant labels and translate it into $\{1,\ldots,N_0\}$.
The fixed-pair identification of \cite[(2.10)]{CS} relates its coefficients to Ext in $\OO$.

\section{Uniform twisting and completion bounds}\label{sec:twist}
In this section $F=\LL T_s$ and $G=\RR G_s$ are the derived twisting
and completion functors for a fixed even simple reflection $s$;
the constants below work for every such $s$. They should be
distinguished from the natural-module translation functors $F_i,E_i$
used later. We first bound the total multiplicity of a fixed simple
in the images of all simples. These column bounds will allow us to
sum Ext comparisons over the target of Ext.

Choose a positive integer $D$ bounding the composition length of every ordinary integral $\g_0$-Verma module. Such a bound exists for fixed $\g_0$ by ordinary finite-Weyl-group Kazhdan--Lusztig theory; this uniformity is also used in \cite[Appendix~B.1]{CS}. Set
\begin{equation}\label{eq:constants}
 R=2^A|W|D,\qquad K=\max\{1,R(|W|D+1)\},\qquad K'=K+1.
\end{equation}
These constants depend only on $\g$, not on weights, blocks, or homological degrees.

\begin{lemma}[Reverse restriction column]\label{lem:restriction}
For every ordinary integral simple $L_0(\tau)$,
\[
 \sum_{\nu}[\Res_{\g_0}L(\nu):L_0(\tau)]\leq R.
\]
\end{lemma}
\begin{proof}
As $L(\nu)$ is a quotient of $M(\nu)$, it suffices to consider the
restriction of the latter. It has a Verma flag with factors $M_0(\nu+\eta)$,
where $\eta$ ranges over the weights of $\Lambda(\g_{-1})$, counted with
multiplicity. If $L_0(\tau)$ occurs in $M_0(\nu+\eta)$, equality of
ordinary central characters forces $\nu+\eta\in W\mathbin{\cdot}\tau$.
For each $\eta$ there are at most $|W|$ such $\nu$, each contributing at
most $D$. Summing over the $2^A$ weights with multiplicity gives the bound.
\end{proof}

\begin{lemma}[Ordinary twisting column]\label{lem:ordinary}
For $F_0=\LL T_s^0$ and every ordinary integral simple $L_0(\tau)$,
\[
 \sum_{\beta}\sum_{i=-1}^{0}
 [H^iF_0L_0(\beta):L_0(\tau)]\leq |W|D+1.
\]
\end{lemma}
\begin{proof}
Right exactness makes $T_s^0L_0(\beta)$ a quotient of $T_s^0M_0(\beta)$. The latter has the character of $M_0(s\mathbin{\cdot}\beta)$, hence length at most $D$. Twisting preserves the ordinary central character, so at most $|W|$ input simples can contribute to the fixed output $L_0(\tau)$. On a simple, $L_1T_s^0$ is that simple or zero, by the usual finite/free alternative. This adds at most one to the column.
\end{proof}

\begin{proposition}[Super twisting column]\label{prop:column}
For every integral simple $L(\mu)$,
\begin{equation}\label{eq:column}
 \sum_{\nu}\sum_{i=-1}^{0}[H^iFL(\nu):L(\mu)]\leq K.
\end{equation}
\end{proposition}
\begin{proof}
The ordinary highest-weight simple $L_0(\mu)$ occurs in $\Res L(\mu)$. Exactness of restriction therefore gives
\[
 [X:L(\mu)]\leq[\Res X:L_0(\mu)]
\]
for finite-length $X$. Restriction commutes with derived twisting by the cited CM identity. Applying long exact cohomology sequences to a composition series of $\Res L(\nu)$ gives
\begin{align*}
 &\sum_{i=-1}^{0}[H^iF_0\Res L(\nu):L_0(\mu)]\\
 &\hspace{8mm}\leq\sum_{\beta}[\Res L(\nu):L_0(\beta)]
       \sum_{i=-1}^{0}[H^iF_0L_0(\beta):L_0(\mu)].
\end{align*}
Summing over $\nu$ and interchanging the nonnegative sums, we obtain
$R(|W|D+1)\leq K$ by Lemmas~\ref{lem:restriction} and \ref{lem:ordinary}.
\end{proof}

\begin{lemma}[Amplitude and columns for inverse completion]\label{lem:inverse}
On modules, $G=F^{-1}=\RR G_s$ has cohomology only in degrees $0,1$, and
\[
 \sum_{\nu}\sum_{i=0}^{1}[H^iGL(\nu):L(\mu)]\leq K'
\]
for every integral simple $L(\mu)$.
\end{lemma}
\begin{proof}
The amplitude of $F$ gives, by truncation of bounded complexes,
\[
 F(D^{\leq r})\subseteq D^{\leq r},\qquad
 F(D^{\geq r})\subseteq D^{\geq r-1}.
\]
For a module $X$ and $Y\in D^{\leq-1}$,
$\Hom(Y,GX)=\Hom(FY,X)=0$, so $GX\in D^{\geq0}$.
For $Y\in D^{\geq2}$,
$\Hom(GX,Y)=\Hom(X,FY)=0$, so $GX\in D^{\leq1}$.
This proves the asserted amplitude.

By \cite[Proposition~5.11]{CM}, $G=\RR G_s$. The character equality in
the proof of \cite[Lemma~5.16]{CM} gives
\[
 [G_sL(\nu):L(\mu)]=[T_sL(\nu):L(\mu)].
\]
Characters determine these finite-length multiplicities in the fixed parity component, so Proposition~\ref{prop:column} bounds the degree-zero column by $K$. Finally $R^1G_s$ is the maximal $s$-finite quotient. On a simple it is that simple or zero, contributing at most one to a column.
\end{proof}

\begin{proposition}[Two-sided Ext-growth comparison]\label{prop:transfer}
Suppose $M,N$ are integral modules and $FM\simeq N$ in the bounded derived category. For every $j\geq0$,
\begin{align}
 p_j(M)&\leq K\bigl(p_j(N)+p_{j+1}(N)\bigr),\label{eq:forward}\\
 p_j(N)&\leq K'\bigl(p_j(M)+p_{j-1}(M)\bigr).\label{eq:reverse}
\end{align}
Consequently $c_{\OO}(M)=c_{\OO}(N)$.
\end{proposition}
\begin{proof}
Derived equivalence identifies $\Ext^j(M,L(\nu))$ with $\Hom(N,FL(\nu)[j])$. The cohomology triangle
\[
 H^{-1}(FL(\nu))[1]\longrightarrow FL(\nu)
 \longrightarrow H^0(FL(\nu))\longrightarrow
\]
bounds its dimension by
\[
 \dim\Ext^{j+1}(N,H^{-1}FL(\nu))+
 \dim\Ext^j(N,H^0FL(\nu)).
\]
For a finite-length module $X$, a composition series and the long exact Ext sequence give
\[
 \dim\Ext^r(N,X)\leq\sum_{\mu}[X:L(\mu)]\dim\Ext^r(N,L(\mu)).
\]
Sum over $\nu$ and apply the column bound to obtain \eqref{eq:forward}.

For the reverse comparison, use $\Hom(N,L(\nu)[j])\simeq\Hom(M,GL(\nu)[j])$. The degree-one cohomology object of $GL(\nu)$ is shifted by $-1$. Lemma~\ref{lem:inverse} therefore gives the degrees $j$ and $j-1$, proving \eqref{eq:reverse}. The two inequalities preserve polynomial upper growth orders and eventual
vanishing in both directions, hence the complexities agree.
\end{proof}

\begin{corollary}[Even Weyl-orbit invariance for Vermas]\label{cor:orbit}
If $f^-$ is the anti-dominant member of $Wf$, then
\[
                    c_{\OO}(M(f))=c_{\OO}(M(f^-)).
\]
Moreover, for every $B\in Wf^-$ and every $j$,
\begin{equation}\label{eq:iterate}
 p_j(M(B))\leq(2K)^L\sum_{r=0}^{L}p_{j+r}(M(f^-)).
\end{equation}
\end{corollary}
\begin{proof}
Sort the two rows through at most $L$ strict downward simple reflections. At each step a Verma is free over the relevant negative even root, so its degree $-1$ twisting cohomology vanishes. CM Lemma~5.7 identifies its twist with the next Verma. Proposition~\ref{prop:transfer} proves equality of complexity at each step. Iterating \eqref{eq:forward} for $t\leq L$ steps yields a binomial sum with coefficients $K^t\binom tr$. Since $K\geq1$, each coefficient is at most $(2K)^L$. Extending the nonnegative sum to shifts up to $L$ gives \eqref{eq:iterate}.
Only strict descents are used, so the argument also applies to singular
orbits and to $L=0$. For $j<0$ the left-hand side is zero.
\end{proof}

\section{A nonzero specialized quotient coefficient}\label{sec:coefficient}
Fix an anti-dominant integral source $f$ of atypicality $k\geq1$, with decomposition \eqref{eq:decomp}. Let $m_b$ denote the multiplicity of $b$ in the paired multiset, so $\sum_bm_b=k$. Choose an integer $M_*$ strictly larger than every source label. For
\[
 M_*\leq c_1\leq\cdots\leq c_k,
\]
let $\nu_c$ be the anti-dominant tuple with residual lists $a,e$ and paired labels $c_1,\ldots,c_k$. It has the same core and central character as $f$ and atypicality $k$.

Write $\pi$ for the map from mixed tensors to the BG symmetric
quotient. In the quotient let $u_f$ be the PBW monomial of the source, with $x$ labels in nondecreasing and $y$ labels in nonincreasing order. Write $x_a=\prod x_{a_i}$ and $y_e=\prod y_{e_i}$ in those orders. BG Theorem~B.2(3) gives
\begin{equation}\label{eq:bg}
 d_{\nu_c}=q^{-\binom k2}x_a z_{c_1}\cdots z_{c_k}y_e.
\end{equation}
The normalization exponent counting residual labels larger than paired
target labels vanishes by the choice of $M_*$.

The PBW relations needed here are
\begin{align}
 x_jx_i&=q x_ix_j,&y_iy_j&=q y_jy_i &&(i<j),\label{eq:same}\\
 y_ix_j&=x_jy_i &&&&(i\ne j),\label{eq:mixed}\\
 y_ix_i&=q x_iy_i+(q-q^{-1})\sum_{r\geq1}(-q)^r x_{i-r}y_{i-r}.
 \label{eq:contract}
\end{align}
The last sum is truncated by the finite alphabet. At $q=-1$ it disappears, and the BG element $z_c$ specializes to $\sum_{b\leq c}x_by_b$.

\begin{lemma}[Legitimate specialization]\label{lem:specialization}
Every PBW coefficient in \eqref{eq:bg} is a Laurent polynomial in $q$. Its value at $q=-1$ may be computed using the specialized relations above.
\end{lemma}
\begin{proof}
Work over $\Z[q,q^{-1}]$. The displayed rewriting relations have coefficients in this ring. A mixed contraction lowers the total label sum; noncontracting swaps lower the relevant normal-order inversion count. In a finite alphabet this gives a terminating reduction to PBW normal words. Their independence over $\mathbb Q(q)$, supplied by BG Theorem~B.2, implies independence over $\Z[q,q^{-1}]$. Thus the normal-word span is a free integral form, in which coefficient
extraction commutes with specialization at $q=-1$; the only inverted
scalars are powers of $q$.
\end{proof}

\begin{proposition}[Signed multinomial coefficient]\label{prop:multinomial}
Put
\[
 R_f=\frac{k!}{\prod_bm_b!},\qquad
 E_f=\sum_bm_b\bigl(\#\{i:a_i>b\}+\#\{i:e_i>b\}\bigr).
\]
For every remote target above,
\begin{equation}\label{eq:sign}
 \left.[u_f]d_{\nu_c}\right|_{q=-1}=(-1)^{E_f}R_f.
\end{equation}
In particular, the absolute value is $R_f>0$.
\end{proposition}
\begin{proof}
At $q=-1$, choose one index $j_r\leq c_r$ from each $z_{c_r}$. Since mixed contractions vanish, normal ordering preserves each $x$-label count and each $y$-label count. To obtain $u_f$, the chosen indices must therefore be a permutation of the paired multiset $(b_1,\ldots,b_k)$. This remains true if a paired label also occurs in a residual list: subtracting the fixed residual multiplicities determines exactly the same paired counts. Conversely every such multiset permutation is allowed, because $c_r\geq M_*>\max_i b_i$. There are $R_f$ choices.

For each choice, pass from the product of pair factors to
\[
 (x_{j_1}y_{j_1})\cdots(x_{j_k}y_{j_k})
 \quad\longmapsto\quad
 x_{j_1}\cdots x_{j_k}y_{j_k}\cdots y_{j_1}.
\]
Each pair of positions contributes a minus sign. For equal indices this comes from $y_ix_i=-x_iy_i$; for unequal indices it comes from reversing the two distinct $y$'s. The total sign $(-1)^{\binom k2}$ cancels the prefactor in \eqref{eq:bg}. Sorting the paired $x$ word and the reversed paired $y$ word contributes the square of the same inversion sign, hence $+1$.

The remaining same-side swaps place the residual words $x_a$ and $y_e$ in the full source order. A selected label $b$ crosses each residual left or right label greater than $b$ once. The resulting sign is $(-1)^{E_f}$, independent of the selected permutation. Equal labels cause no same-side swap sign. All $R_f$ contributions therefore agree, proving \eqref{eq:sign}.
\end{proof}

\begin{lemma}[Projection of the dual basis]\label{lem:dual-projection}
For any anti-dominant integral tuples $f,\nu$, in a sufficiently large
finite interval containing their entries one has
\begin{equation}\label{eq:quotient}
 [u_f]d_\nu=\sum_{B\in Wf}q^{\ell(B)}p_{B,\nu}(-q),
\end{equation}
where the sum runs over distinct ordered tuples and $\ell(B)$ counts
strict inversions in the left row and strict ascents in the right.
\end{lemma}
\begin{proof}
Use the common translation of labels from Section~\ref{sec:inputs}.
In the finite tensor space the monomials $v_B$ are orthonormal for
the symmetric bilinear form, and the tensor bases $b_A$ and $b_D^*$
satisfy $(b_A,b_D^*)=\delta_{AD}$ \cite[Appendix~B, (B.5)--(B.6) and the proof of Theorem~4.27]{BG}.
The inverse change of basis in \cite[Section~2.3]{CS} gives
\[
 v_B=\sum_A p_{B,A}(-q)b_A,\qquad
 [v_B]b_\nu^*=(v_B,b_\nu^*)=p_{B,\nu}(-q).
\]
Here (2.9)--(2.10) of \cite{CS} identify the finite-interval
coefficients with the ambient standard-to-simple Ext polynomials for
the indicated pairs, as also explained after \cite[Corollary~5.30]{BLW}. Since $\nu$ is anti-dominant,
$\pi(b_\nu^*)=d_\nu$ by \cite[Theorem~B.2(2)]{BG}.
The same-row relations give $\pi(v_B)=q^{\ell(B)}u_f$ for $B\in Wf$.
Every other ordered tuple has different row multisets and gives a
different PBW monomial. Taking the $u_f$-coefficient proves the formula.
\end{proof}

\begin{proposition}[Unsigned orbit lower bound]\label{prop:orbit-lower}
For each remote target,
\begin{equation}\label{eq:orbit-lower}
 \sum_{B\in Wf} p_{B,\nu_c}(1)\geq R_f .
\end{equation}
\end{proposition}
\begin{proof}
Take $\nu=\nu_c$ in Lemma~\ref{lem:dual-projection} and set $q=-1$.
The coefficient on the left has absolute value $R_f$ by
Proposition~\ref{prop:multinomial}. On the right each $p_{B,\nu_c}(1)$
is a sum of Ext dimensions. The triangle inequality gives the result.
\end{proof}

\begin{remark}
The signed identity \eqref{eq:quotient} allows cancellation. Its
specialization bounds the sum over the orbit, not an individual Ext row.
Corollary~\ref{cor:orbit} transfers this lower bound to a single source
in the next section.
\end{remark}

\section{Fixed-window growth and the integral Verma formula}\label{sec:growth}
The central height between the source orbit and a remote target is
\begin{equation}\label{eq:height}
 h=\nu_c(z)-B(z)=\sum_{i=1}^k c_i-\sum_{i=1}^k b_i,
 \qquad B\in Wf.
\end{equation}
Indeed, the $z$-eigenvalue difference is one half of the change in the sum of both label rows. The residual core is fixed and each paired-label change appears twice. The height is unchanged by the even Weyl group. By \eqref{eq:height-input}, every nonzero coefficient of $p_{B,\nu_c}$ lies in
\begin{equation}\label{eq:window}
                         h-A\leq j\leq h+L.
\end{equation}

\begin{theorem}[Explicit fixed-window lower bound]\label{thm:window}
Let $f$, $M_*$ and $m_b$ be as in Section~\ref{sec:coefficient}.
Set $h_0=kM_*-\sum_i b_i$ and
\[
                     C_{\g}=|W|(2K)^L(L+1).
\]
For every integer $N\geq0$, with $h=h_0+N$,
\begin{equation}\label{eq:lower-final}
 \sum_{j=h-A}^{h+2L}p_j(M(f))
 \ \geq\ \frac{1}{C_{\g}\prod_bm_b!}\binom{N+k-1}{k-1}.
\end{equation}
The convention $p_j=0$ for $j<0$ applies. In particular, the window has the fixed length $A+2L+1$.
\end{theorem}
\begin{proof}
Choose $c_i=M_*+t_i$ with
\[
             0\leq t_1\leq\cdots\leq t_k,\qquad \sum_i t_i=N.
\]
Sorting the $\binom{N+k-1}{k-1}$ weak ordered $k$-compositions of $N$
has fibers of size at most $k!$. Thus there are at least
$\binom{N+k-1}{k-1}/k!$ distinct target simples, all of height $h=h_0+N$.

Sum Proposition~\ref{prop:orbit-lower} over these targets. Their Ext degrees lie in \eqref{eq:window}, giving
\begin{equation}\label{eq:aggregate}
 \sum_{B\in Wf}\sum_{j=h-A}^{h+L}p_j(M(B))
 \geq \frac{1}{\prod_bm_b!}\binom{N+k-1}{k-1}.
\end{equation}
Apply \eqref{eq:iterate} to each $B$. The shifts enlarge the upper endpoint
to $h+2L$ and repeat each degree at most $L+1$ times. Since $|Wf|\leq |W|$,
the left side of \eqref{eq:aggregate} is at most
\[
 |W|(2K)^L(L+1)\sum_{j=h-A}^{h+2L}p_j(M(f)).
\]
This proves \eqref{eq:lower-final}, with constants independent of $N$
and the remote labels. For each $N$ the target set is finite, so a common
finite alphabet suffices.
\end{proof}

\begin{proof}[Integral case of Theorem~\ref{thm:verma-main}]
First take an anti-dominant source $f$ with atypicality $k\geq2$. If $c_{\OO}(M(f))\leq k-1$, then $p_j(M(f))=O(j^{k-2})$. The left side of \eqref{eq:lower-final} has a fixed number of terms with $j=N+O(1)$, and hence is $O(N^{k-2})$. Its right side has degree $k-1$ with positive leading coefficient. This is a contradiction. Thus $c_{\OO}(M(f))\geq k$.

For $k=1$, \eqref{eq:lower-final} likewise excludes eventual vanishing.
The reverse bound $c_{\OO}(M(f))\leq k$ follows from
\cite[Theorem~7.6]{CS}, which also treats $k=0$ (including $m=0$ or $n=0$).

For an arbitrary integral $\lambda$, take the anti-dominant member of its even Weyl orbit. Atypicality is constant on this orbit, and Corollary~\ref{cor:orbit} preserves complexity. The anti-dominant equality therefore proves the assertion for $\lambda$.
\end{proof}

\section{Extension to arbitrary distinguished highest weights}\label{sec:nonintegral}
The reduction to integral blocks will be used for both standard and simple modules. On a nonintegral block, fix the parity at one base weight and extend it over the root lattice by the parity of roots. The two choices differ by a global parity reversal and give the same Ext dimensions and complexity. The estimates in Section~\ref{sec:growth} provide the cumulative lower bound needed for tensor products of Verma modules.

\begin{lemma}[Growth under external tensor products]\label{lem:tensor-verma}
Let $X_a$ be nonzero objects in consistent-parity blocks of
$\mathcal O$ for $\mathfrak g_a=\gl(m_a|n_a)$, $1\le a\le r$,
$r\ge1$. Write $\beta_a(j)=p_j(X_a)$ and
$B_a(T)=\sum_{j=0}^T\beta_a(j)$. Suppose that there are integers
$d_a\ge0$ with the following properties. If $d_a=0$, the sequence
$\beta_a$ has finite support. If $d_a>0$, then
\begin{equation}\label{eq:factor-cumulative}
 \beta_a(j)=O((j+1)^{d_a-1}),\qquad B_a(T)\gg T^{d_a}
 \quad(T\gg0).
\end{equation}
Then $c_{\OO}(\boxtimes_a X_a)=\sum_a d_a$.
\end{lemma}
\begin{proof}
In a product of blocks the simples and their projective covers are
external products of those in the factors. In the basic algebra
description of \cite[Theorem~2.6 and Remark~2.7]{Survey}, the
idempotents of the tensor product are indexed by tuples, and their
principal projectives are the tensor products of the corresponding
factor projectives. Choose the base parities so that their sum is the
parity on the product. There is one simple for each tuple in this
component. Tensoring projective resolutions over $\C$ and totalizing gives
\[
 \Ext^j(\boxtimes_a X_a,\boxtimes_a L_a(\mu_a))
 \cong\bigoplus_{j_1+\cdots+j_r=j}
       \bigotimes_a\Ext^{j_a}(X_a,L_a(\mu_a)).
\]
Summing over $\mu_a$ gives a convolution of nonnegative sequences,
\begin{equation}\label{eq:tensor-convolution}
 \beta(j):=p_j(\boxtimes_a X_a)=(\beta_1*\cdots*\beta_r)(j).
\end{equation}
All sums in a fixed degree are finite. Put $D=\sum_a d_a$.
When $D>0$, convolving bounds of orders $d_a-1$ and $d_b-1$ for
two factors with $d_a,d_b>0$ gives a bound of order $d_a+d_b-1$,
since there are at most $j+1$ summands. Factors of finite support
give finite sums of shifts. Hence $\beta(j)=O((j+1)^{D-1})$. Also,
\begin{equation}\label{eq:tensor-cumulative}
 \sum_{j=0}^{T}\beta(j)\geq\prod_a B_a(\lfloor T/r\rfloor)
 \gg T^D ,
\end{equation}
since all the retained tuples have total degree at most $T$, and
$\beta_a(0)>0$ by the existence of a simple quotient.
A smaller complexity would give a cumulative bound $O(T^{D-1})$
(including boundedness when $D=1$). If $D=0$, the convolution has
finite support.
\end{proof}

\begin{remark}\label{rem:verma-product}
For an integral Verma factor $X_a=M_a$ of atypicality $k_a$ the lemma
applies with $d_a=k_a$. The pointwise upper estimate and the typical
case follow from \cite[Theorem~7.6]{CS}. For $k_a>0$,
Theorem~\ref{thm:window} bounds the total in each fixed-width window
for the anti-dominant orbit member below by a positive multiple of
$N^{k_a-1}$. Iterating \eqref{eq:reverse} along at most
$\ell(w_{0,a})$ descending reflections gives the same order for $M_a$,
with a fixed enlargement of the window and a constant independent of
$N$. For $T/2\le N\le 3T/4$, these windows lie in $[0,T]$ when $T$
is large. Each degree lies in at most a fixed number of these windows. Summing gives $B_a(T)\gg T^{k_a}$.
\end{remark}

\begin{corollary}[Nonintegral distinguished Vermas]\label{cor:nonintegral}
For $\g=\gl(m|n)$ with its distinguished Borel and every highest weight $\lambda$ over $\C$, without an integrality assumption,
\[
                       c_{\OO}(M(\lambda))=\atyp(\lambda).
\]
\end{corollary}
\begin{proof}
If $m=n=0$, the category is semisimple. Otherwise apply the exact
highest-weight block equivalences of Cheng, Mazorchuk and Wang
\cite[Section~3]{CMW}.

Use shifted coordinate labels defined with a half-sum Weyl vector $\rho$; for the distinguished Borel these differ from the labels of Section~\ref{sec:inputs} by a common scalar. Partition the labels into their residue classes in $\C/\Z$, as in \cite[(3.2)]{CMW}, and choose one ordering $C_1,\ldots,C_r$ of the classes. First arrange each parity row in this same class order. Every required adjacent interchange is between different residue classes, so the nonintegral even twisting equivalences of \cite[Proposition~3.9]{CMW} apply. Next merge the two rows, using odd adjacent interchanges only between different classes, to obtain the parity-class word
\[
 [\text{even}(C_1),\text{odd}(C_1)]\,
 [\text{even}(C_2),\text{odd}(C_2)]\,\cdots\,
 [\text{even}(C_r),\text{odd}(C_r)].
\]
The nonintegral odd moves preserve Verma modules with the relabelling specified in \cite[Lemma~3.7 and Proposition~3.8]{CMW}. This is an allowed choice in the reduction of \cite[Section~3.7 and Theorem~3.10]{CMW}.

The resulting integral root subalgebra is the Levi algebra
\[
                 \mathfrak l=\bigoplus_{t=1}^r\gl(m_t|n_t).
\]
Its inherited Borel in each factor has parity word $0^{m_t}1^{n_t}$, and is therefore distinguished. The parabolic block equivalence in \cite[Proposition~3.6]{CMW} sends Levi Vermas to ambient Vermas. Its inverse, followed by the one-dimensional supertrace shifts of \cite[Lemma~3.5]{CMW}, consequently sends the original Verma to
\[
                              \boxtimes_{t=1}^r M_t,
\]
where each $M_t$ is an integer-coordinate distinguished Verma. This includes purely even factors ($m_t=0$ or $n_t=0$).

We next check additivity of atypicality under the equivalence. Nonintegral even twists permute the shifted labels within parity. Under an allowed odd reflection at $\alpha$, the highest weight changes to $\lambda-\alpha$ and the Weyl vector to $\rho+\alpha$, so the shifted labels are unchanged. Equal even--odd shifted labels therefore stay in the same residue class. If $\rho_{\g}$ is the half-sum Weyl vector for the reordered ambient Borel and $\rho_{\mathfrak l_t}$ that for its $t$th Levi factor, then
\begin{equation}\label{eq:rho-correction}
 \left.\rho_{\g}\right|_{\h_t}-\rho_{\mathfrak l_t}
  =\frac12\left(\sum_{u>t}(m_u-n_u)-\sum_{u<t}(m_u-n_u)\right)
                      \mathbf 1_{m_t|n_t},
\end{equation}
where $\mathbf 1_{m_t|n_t}=\sum_i\varepsilon_i-\sum_j\delta_j$ is the supertrace weight of that factor. It pairs with every even or odd coordinate basis weight as $1$. To verify \eqref{eq:rho-correction}, group the cross-factor positive roots according to the other factor: each later factor contributes $(m_u-n_u)/2$ to the pairing, while each earlier factor contributes its negative. Roots internal to the factor give $\rho_{\mathfrak l_t}$ itself.
Hence passage to the Levi shifts all labels in a given factor by the same scalar. The final integrality shifts do the same. Neither operation changes the equalities defining its disjoint even--odd pairs, and consequently
\begin{equation}\label{eq:atyp-additive}
                         \atyp(\lambda)=\sum_t\atyp(M_t).
\end{equation}

The equivalence bijects the simples and preserves every Ext group.
Since Ext between distinct blocks vanishes, it preserves the total
Ext sequence in \eqref{eq:p}. Lemma~\ref{lem:tensor-verma}, Remark~\ref{rem:verma-product} and \eqref{eq:atyp-additive} now give the corollary.
\end{proof}

\begin{remark}
The same block equivalence applies to simples; the required growth estimates
for the integral factors are established in Section~\ref{subsec:all-simple}.
\end{remark}

\section{Fixed-target support and uniform inverse-KL coefficients}\label{sec:simple-upper}
We now fix a simple target and vary the Verma source. For an integral
weight $\lambda$ of atypicality $k\geq1$, set
\begin{equation}\label{eq:column-def}
 C_{\kappa,\lambda}(j)=\dim\Ext^j_{\OO}(M(\kappa),L(\lambda)),\qquad
 a_\lambda(j)=\sum_\kappa C_{\kappa,\lambda}(j).
\end{equation}
By \cite[(2.6) and Section~7.3]{CS}, $a_\lambda(j)=\dim H^j(\mathfrak n,L(\lambda))$,
where $\mathfrak n$ is the positive nilpotent subalgebra. Write
$c_{\mathfrak n}(L(\lambda))$ for its growth complexity, with the same
eventual-zero convention as for $c_{\OO}$. To bound this column, we count
its support and then bound the multiplicity of each contributing source.

\begin{lemma}[Maximum-label control]\label{lem:maximum}
If $C_{\kappa,\lambda}(j)\ne0$, every shifted label of $\kappa$ is at most the largest shifted label $B$ of $\lambda$. Its core is the core of $\lambda$.
\end{lemma}
\begin{proof}
The ambient support theorem \cite[Theorem~3.2]{CS} says that $\kappa$ is below $\lambda$ in the Bruhat order. In the generating description of that order \cite[Section~2.2]{CS}, a downward even reflection permutes labels within a row. A positive atypical odd lowering replaces $\xi$ by $\xi-(\varepsilon_i-\delta_j)$ when the two corresponding shifted labels agree. Both of those labels decrease by one. Thus neither kind of downward step increases the maximum label.

Even steps preserve the signed core. An odd step removes one entry from each
row at a given label and adds one to each row at the preceding label;
it therefore preserves every difference $l_t-r_t$, including at repeated
labels. The residual core is thus unchanged.
\end{proof}

\begin{theorem}[Fixed-column support]\label{thm:column-support}
Let $b_1\leq\cdots\leq b_k$ be the common labels of $\lambda$, put $S=\sum_i b_i$, and set $H=kB-S\geq0$. For every integer $j\geq1$,
\begin{equation}\label{eq:column-support}
 \#\{\kappa:C_{\kappa,\lambda}(j)\ne0\}
 \leq |W|(A+L+1)\binom{H+j+A+k-1}{k-1}.
\end{equation}
\end{theorem}
\begin{proof}
For a contributing source $\kappa$, write $c_1\leq\cdots\leq c_k$ for its common-label multiset. Lemma~\ref{lem:maximum} gives $c_i\leq B$, and the residual core is fixed. The central height is
\[
 h=\lambda(z)-\kappa(z)=S-\sum_i c_i.
\]
This uses the same $z=(\tfrac12 I_m,-\tfrac12 I_n)$ as \eqref{eq:height}: each paired-label difference contributes twice to the sum of both rows and is then divided by two. Equivalently one may use $\operatorname{diag}(I_m,0_n)$, since the difference is central and cancels inside this block.
Set $t_i=B-c_i\geq0$. Then
\[
                         \sum_i t_i=H+h.
\]
By \eqref{eq:height-input}, there are at most $A+L+1$ possible values of
$h$, all at most $j+A$. For each $h$ the number of deficit multisets is
bounded by the number of ordered weak compositions
$\binom{H+h+k-1}{k-1}$. The core and paired multiset determine both row
multisets, hence at most $m!n!=|W|$ ordered weights. Monotonicity of
the binomial coefficient gives \eqref{eq:column-support}.
\end{proof}

\subsection{Target annihilation and a local vacant-gap step}
Put $t=\min(\text{all shifted labels of }\lambda)$. In our shifted labels
the translation functors act as follows. Tensoring with the natural module and projecting to the relevant block gives $F_a$; its exact adjoint $E_a$ tensors with the natural dual and projects back. Their eligible single-entry changes in a Verma flag are
\[
\begin{array}{c|cc}
 &\text{left row}&\text{right row}\\ \hline
 F_a&a\mapsto a+1&a+1\mapsto a\\
 E_a&a+1\mapsto a&a\mapsto a+1.
\end{array}
\]
Indeed, adding an even natural weight raises a left label, whereas adding an odd natural weight lowers a right label because $(\delta_q,\delta_q)=-1$. These descriptions are understood block by block; the opposite projections give the adjunction in each use.

\begin{lemma}[Low-label annihilation]\label{lem:target-annihilation}
For every integer $a<t-1$, both translations at $a,a+1$ kill $L(\lambda)$.
\end{lemma}
\begin{proof}
Neither $a$ nor $a+1$ occurs in the target tuple. The standard-flag formula of \cite[Corollary~4.25]{Br} has no eligible factor, so $E_aM(\lambda)=F_aM(\lambda)=0$. The functors are exact \cite[Lemma~4.23]{Br}, and $M(\lambda)$ surjects onto $L(\lambda)$. Hence $E_aL(\lambda)=F_aL(\lambda)=0$.
\end{proof}

\begin{lemma}[Vacant-gap coefficient propagation]\label{lem:gap-step}
Suppose a current source $\kappa$ has equal multiplicity $s\geq1$ of a label $a<t-1$ in its two rows, and $a+1$ is absent from both rows. Fix one left occurrence of $a$. For each of the $s$ right occurrences, let $\kappa_q$ be obtained by raising that occurrence and the chosen left occurrence to $a+1$. Then, for $j\geq1$,
\begin{equation}\label{eq:gap-step}
 C_{\kappa,\lambda}(j)
 \leq\sum_{q=1}^{s}C_{\kappa_q,\lambda}(j-1),
 \qquad C_{\kappa,\lambda}(0)=0.
\end{equation}
No maximality assumption on $a$ among the other source labels is required.
\end{lemma}
\begin{proof}
Raise only the chosen left occurrence to form $\kappa'$. Let $T$ tensor with the natural dual and project from its block to that of $\kappa$. In the free abelian group on integer labels, the required change of signed core is $[a]-[a+1]$. Thus the only eligible operations on $M(\kappa')$ lower its sole left $a+1$, giving $M(\kappa)$, or raise one of its $s$ right occurrences of $a$, giving $M(\kappa_q)$. No other label change has the required signed-core difference.

The difference of highest weights $\kappa_q-\kappa=\varepsilon_p-\delta_q$
is a positive odd root for the distinguished Borel. The dominance-ordered flag of \cite[Lemma~4.24 and Corollary~4.25]{Br} therefore places $M(\kappa)$ as its last quotient. We obtain
\begin{equation}\label{eq:local-standard-sequence}
 0\longrightarrow N\longrightarrow TM(\kappa')
   \longrightarrow M(\kappa)\longrightarrow0,
\end{equation}
where $N$ has the $s$ standards $M(\kappa_q)$ as its flag factors, counted with their occurrence multiplicity. Under the hypotheses of this lemma, the local sequence of
\cite[proof of Lemma~7.9, (7.3)]{CS} holds without requiring $a$ to be maximal.

The exact adjoint $T^*$ is the opposite natural translation at these labels, and Lemma~\ref{lem:target-annihilation} gives $T^*L(\lambda)=0$. Exact biadjunction makes $T$ preserve projectives, so derived adjunction yields
\[
 \Ext^d(TM(\kappa'),L(\lambda))
 \cong\Ext^d(M(\kappa'),T^*L(\lambda))=0\qquad(d\geq0).
\]
The long exact sequence of \eqref{eq:local-standard-sequence} consequently gives
\[
 \Ext^j(M(\kappa),L(\lambda))
 \cong\Ext^{j-1}(N,L(\lambda))\qquad(j\geq1).
\]
The long exact sequences for the Verma flag of $N$ bound the latter
dimension by the sum in \eqref{eq:gap-step}. In degree zero the group
vanishes, since the unique simple head of $M(\kappa)$ is $L(\kappa)$ and
$\kappa\ne\lambda$ by the presence of a label below $t$.

After one raised-pair step, that pair is unique at $a+1$. If the next destination is vacant, the next instance of \eqref{eq:gap-step} has $s=1$. Raising through a long empty interval therefore incurs only the initial $s$ branches, not a branching factor at every unit of distance.
\end{proof}

\subsection{Collision-free compression and a finite terminal window}
The aim is a finite interval for the labels, rather than a prescribed
set of distinct paired values. Pairs already sufficiently close to
$t$ can stay in place, even if repeated. The proof moves each other
pair only through vacant values in the full ordered source.

\begin{lemma}[Packed-pair compression]\label{lem:packed-compression}
For every contributing source $\kappa$ and every degree $j\geq0$,
\begin{equation}\label{eq:compressed-coefficient}
 C_{\kappa,\lambda}(j)
 \leq\sum_{\ell}C_{\tau_\ell,\lambda}(j-d_\ell),
\end{equation}
where there are at most $k!$ terminal terms, $d_\ell\geq0$, and every label of every $\tau_\ell$ lies in $[t-k,B]$. Negative-degree terms are zero. The terminal-term bound is independent of all source gaps.
\end{lemma}
\begin{proof}
By Lemma~\ref{lem:maximum}, all original source labels are at most $B$ and the core equals that of $\lambda$. The core has no label below $t$. Consequently every source label below $t$ has equal left and right multiplicities and belongs entirely to common pairs. Let $r\leq k$ count these pairs with multiplicity. The labels at least $t$ will be left untouched.

On each branch, process the low pairs one at a time. After $p$ pairs have been processed, maintain the invariant
\begin{equation}\label{eq:packing-invariant}
             \text{every processed pair has label at least }t-p.
\end{equation}
It is vacuous at $p=0$. Choose the largest unprocessed label $a$ and put $d=t-p-1$.
If $a\geq d$, mark one equal pair at $a$ as processed without changing the source. If $a<d$, fix one left occurrence of $a$ and raise a pair through $a+1,\ldots,d$ using Lemma~\ref{lem:gap-step}. Every unprocessed label is at most $a$, every processed label is at least $t-p=d+1$, and every core or untouched label is at least $t$. Thus every label on this path is vacant in the full source.

In the moving case, the first step branches over the $s$ right occurrences at $a$. On each branch the remaining equal entries may be paired afresh; exactly one left and one right occurrence have been removed from the unprocessed list. The moved pair is unique throughout the subsequent empty gap, so all interior steps are unary. Every translation index is at most $d-1\leq t-2$, and its adjoint kills the fixed target. Stop at $d$ and mark the moved pair. In either case \eqref{eq:packing-invariant} holds with $p+1$. Equal repeated stationary labels are allowed; a processed pair cannot lie at $a$ in a moving case, since then $a<d<t-p$.

Moving a matched pair into a vacant value preserves the signed core and the number $k$ of common pairs. At a branching stage, $s$ is at most the number $r-p$ of unprocessed pairs. After processing this pair, each child has one fewer unprocessed pair. Induction therefore bounds the terminal leaves by $r!\leq k!$: a moving stage has at most $(r-p)$ children, each with at most $(r-p-1)!$ leaves, and a stationary marking has only one child. The bound counts terminal leaves with multiplicity, independently of the
number of unit moves.

After $r$ stages all labels are at least $t-r\geq t-k$. No moved label reaches $t$, so the upper bound $B$ is preserved. Iterating \eqref{eq:gap-step} along this finite tree gives \eqref{eq:compressed-coefficient}, with $d_\ell$ the number of actual unit moves on that branch. If the degree reaches zero before a required move, the current source has
a label below $t$, so its degree-zero coefficient vanishes and the branch
can be omitted. Stationary markings leave the degree unchanged; for $r=0$
the source is already terminal.
\end{proof}

For instance, when $t=0$ and the low paired multiset is
$\{-4,-4,-2\}$, processing the largest remaining pair first puts the
pairs at $-1,-2,-3$. The move of the first pair at $-4$ has two
choices of right occurrence, but subsequent steps of that pair are
unary. In contrast, for $\{-5,-1,-1\}$ the two pairs at $-1$ stay
in place and the last moves to $-3$. These examples describe the
label moves alone; they require no nonvanishing assertion.

\begin{theorem}[Uniform coefficients for a fixed integral target]\label{thm:uniform-coefficient}
Fix an integral target $\lambda$ of atypicality $k\geq1$.
Let $t$ and $B$ be its minimum and maximum shifted labels, and let
$S$ be the sum of its paired labels. Put
\begin{align}
 Q_\lambda&=\{\tau\text{ in the block of }\lambda:
       \text{ all ordered shifted labels lie in }[t-k,B]\},
       \label{eq:terminal-set}\\
 J_\lambda&=S-k(t-k)+L.\label{eq:terminal-degree}
\end{align}
Then $|Q_\lambda|\leq(B-t+k+1)^{m+n}$ and $J_\lambda\geq k^2+L>0$. A valid constant is
\begin{equation}\label{eq:coefficient-constant}
 C_\lambda=k!\max\left\{1,
  \max_{\substack{\tau\in Q_\lambda\\0\leq d\leq J_\lambda}}
       \dim\Ext^d_{\OO}(M(\tau),L(\lambda))\right\}.
\end{equation}
For every integral $\kappa$ and every $j\geq0$,
\begin{equation}\label{eq:uniform-coefficient}
              \dim\Ext^j_{\OO}(M(\kappa),L(\lambda))\leq C_\lambda.
\end{equation}
Alternatively, if $D_k$ is the source-uniform constant of CS Theorem~7.6, one may take
\begin{equation}\label{eq:coefficient-source-constant}
              C_\lambda=k!\max\{1,D_kJ_\lambda^{k-1}\}.
\end{equation}
Both constants may depend on the fixed target, but are independent of
$\kappa$, its label gaps, and $j$.
\end{theorem}
\begin{proof}
The interval in \eqref{eq:terminal-set} has $B-t+k+1$ entries, giving
the stated cardinality bound. For $\tau\in Q_\lambda$, all its $k$ common labels are at least $t-k$. Cancellation of the fixed residual core gives
\[
 \lambda(z)-\tau(z)=S-\sum_{i=1}^k c_i(\tau)
                       \leq S-k(t-k).
\]
Thus \eqref{eq:height-input} bounds every nonzero terminal degree by $J_\lambda$. Each $b_i\geq t$, so $J_\lambda\geq k^2+L>0$. Individual Ext groups are finite dimensional, hence the maximum in \eqref{eq:coefficient-constant} is finite. Lemma~\ref{lem:packed-compression} bounds every contributing entry by at most $k!$ such terminal dimensions. Sources outside the block or outside Bruhat support contribute zero. This proves \eqref{eq:uniform-coefficient}.

For the alternative constant, use the uniform estimate of
\cite[Theorem~7.6]{CS}:
\begin{equation}\label{eq:source-uniform-upper}
 p_d(M(\tau))\leq D_kd^{k-1}
 \quad(\atyp(\tau)=k,\ d\geq1).
\end{equation}
Each terminal coefficient is bounded by its row, and $1\leq d\leq J_\lambda$. The degree-zero entry is at most one. Substitution gives \eqref{eq:coefficient-source-constant}, since the
row estimate is used only for the bounded terminal degrees.
\end{proof}

\begin{corollary}[Sharp upper bound for integral simples]\label{thm:simple-upper}
For $j\geq1$,
\begin{equation}\label{eq:column-growth}
 a_\lambda(j)\leq C_\lambda|W|(A+L+1)
                  \binom{H+j+A+k-1}{k-1}.
\end{equation}
Consequently $a_\lambda(j)=O_\lambda((1+j)^{k-1})$ and
\begin{equation}\label{eq:sharp-simple-upper}
 c_{\mathfrak n}(L(\lambda))\leq k,\qquad
 c_{\OO}(L(\lambda))\leq2k.
\end{equation}
\end{corollary}
\begin{proof}
Multiply the support count of Theorem~\ref{thm:column-support} by the coefficient bound of Theorem~\ref{thm:uniform-coefficient}. The degree-zero column has only the source $\lambda$, with dimension one. Hence the column complexity is at most $k$. Finally \cite[Proposition~7.13]{CS} gives
\[
 c_{\OO}(L(\lambda))\leq k+c_{\mathfrak n}(L(\lambda))\leq2k.
\]
\end{proof}

\begin{remark}[Comparison with the Kac-module case]\label{rem:coefficient-boundary}
In the finite-dimensional/Kac setting, Boe, Kujawa and Nakano bound the
sum of coefficients by $k!$ using monomials indexed by a subset of $S_k$
\cite[Theorem~4.2.1 and its proof]{BKN}. Here $k!$ bounds the number of
terminal branches in the compression, and the maximum over the terminal
window in \eqref{eq:coefficient-constant} may depend on $\lambda$.
For $k=1$ the support and the column sum are bounded independently of
degree. For general $k\geq1$, compression avoids the extra $k-1$ powers
that would result from bounding each column entry by its Verma row in
the original degree. The case $k=0$ follows from finite projective
dimension in typical blocks.
\end{remark}

\section{Uniform row windows and the ambient convolution}\label{sec:simple-general}
To turn a lower bound on the column sum into one on simple-to-simple Ext,
we need row estimates uniform over the contributing sources, both in
size and in the position of their degree windows.

\begin{lemma}[A uniform row window with explicit onset]\label{lem:uniform-row}
Let an integral source $\kappa$ have atypicality $k\geq1$ and common labels $c_1,\ldots,c_k$. If an integer $R_*$ is larger than every source label, then for every integer $N_2\geq0$, setting $h_{\rm row}=kR_*-\sum_i c_i+N_2$ gives
\begin{equation}\label{eq:uniform-row}
 \sum_{r=h_{\rm row}-A-L}^{h_{\rm row}+2L}p_r(M(\kappa))
   \geq\delta\binom{N_2+k-1}{k-1},
\end{equation}
where
\[
 \delta=\frac{1}{C_{\g}k!(2K')^L(L+1)}>0
\]
depends only on $\g,k$, not on $\kappa$, its label gaps, $R_*$, or $N_2$.
\end{lemma}
\begin{proof}
Let $f$ be the anti-dominant representative of $W\kappa$. Apply Theorem~\ref{thm:window} to remote targets with common labels $R_*+t_i$, with $0\leq t_1\leq\cdots\leq t_k$ and sum $N_2$. Since $\prod_bm_b!\leq k!$, it gives the lower bound with constant $(C_{\g}k!)^{-1}$ in the window $[h_{\rm row}-A,h_{\rm row}+2L]$ for $M(f)$.

Descend from $\kappa$ to $f$ in at most $L$ even-simple steps. Iterating the inverse-completion inequality \eqref{eq:reverse} gives
\[
 p_r(M(f))\leq(2K')^L\sum_{v=0}^{L}p_{r-v}(M(\kappa)).
\]
Summing over the original window gives \eqref{eq:uniform-row}, since the
new window is $[h_{\rm row}-A-L,h_{\rm row}+2L]$ and each degree is
counted at most $L+1$ times.
\end{proof}

\begin{proposition}[Synchronized convolution window]\label{prop:synchronized}
Fix an integral target $\lambda$ of atypicality $k>0$. Let $B$ be its
maximum shifted label, let $S$ be the sum of its paired labels, and choose
one integer $R_*>B$. Put
\[
 H_*=kR_*-S,\qquad
 A_\lambda(T)=\sum_{i=0}^{T}a_\lambda(i),
\]
and, for each integer $N\geq1$, define the fixed-width window
\[
 Q_N^*=[N+H_*-A-2L,\ N+H_*+A+2L]\cap\Z.
\]
With $\delta$ as in Lemma~\ref{lem:uniform-row},
\begin{equation}\label{eq:sparse-lower}
 \sum_{j\in Q_N^*}p_j(L(\lambda))
 \geq\frac{\delta}{2^{k-1}(k-1)!}\,
       N^{k-1}A_\lambda(\lfloor N/4\rfloor).
\end{equation}
In particular, if $A_\lambda(T)\geq cT^k$ for some $c>0$ and all
sufficiently large $T$, then $c_{\OO}(L(\lambda))=2k$.
\end{proposition}
\begin{proof}
Write $E_\lambda(j)=p_j(L(\lambda))$ and $P_\kappa(r)=p_r(M(\kappa))$,
with both sequences zero in negative degrees. The ambient identity
\cite[Corollary~3.3 and (3.1)]{CS}, summed over the second simple target, is
\begin{equation}\label{eq:general-convolution}
 E_\lambda(j)=\sum_\kappa\sum_{i+r=j}
                 C_{\kappa,\lambda}(i)P_\kappa(r).
\end{equation}
All terms are nonnegative. This convolution is taken in the full integral
category $\OO$, not in a finite-alphabet quotient (see \cite[Remark~3.4]{CS}).

Lemma~\ref{lem:maximum} makes the chosen $R_*$ larger than every label
of every contributing source, independently of degree. For an entry
$C_{\kappa,\lambda}(i)>0$, write $c_1,\ldots,c_k$ for the paired source
labels and $h_{\rm col}=S-\sum_v c_v$. The height estimate gives
\begin{equation}\label{eq:column-offset}
                         -L\leq h_{\rm col}-i\leq A.
\end{equation}
For $0\leq i\leq\lfloor N/4\rfloor$, apply Lemma~\ref{lem:uniform-row}
with $N_2=N-2i\geq N/2$. Its row height is
\[
 h_{\rm row}=H_*+h_{\rm col}+N-2i.
\]
Every retained total degree satisfies
\[
 i+r\in N+H_*+(h_{\rm col}-i)+[-A-L,2L]
       \subseteq Q_N^*.
\]
Moreover,
\[
 \binom{N_2+k-1}{k-1}\geq
       \frac{N^{k-1}}{2^{k-1}(k-1)!}.
\]
Multiply the row-window bound by $C_{\kappa,\lambda}(i)$ and sum over the
finitely many contributing pairs $(\kappa,i)$ with $i\leq\lfloor N/4\rfloor$
(Corollary~\ref{thm:simple-upper}). Each retained triple $(\kappa,i,r)$
is a distinct nonnegative summand of \eqref{eq:general-convolution} in
the required window, giving \eqref{eq:sparse-lower}.

If $A_\lambda(T)\geq cT^k$, the right side is bounded below by a positive
multiple of $N^{2k-1}$ for all sufficiently large $N$. Complexity at most
$2k-1$ would make the left side $O(N^{2k-2})$, because the window has
fixed width and every $j\in Q_N^*$ is $N+O(1)$. This is impossible.
The reverse bound is Corollary~\ref{thm:simple-upper}.
\end{proof}

\begin{remark}
The choice $N_2=N-2i$ compensates for the column degree and aligns the
row contributions in one window. Equality of the Verma complexities
alone would not provide this uniform estimate.
\end{remark}

\section{Positive cones and the full-escape criterion}\label{sec:escape}
When the kernel in \eqref{eq:local-standard-sequence} is a single Verma
module, dimension shifting preserves the coefficient. We use this to
characterize sharp complexity by the existence of a nonzero source
whose paired labels lie below any prescribed bound.

\begin{lemma}[Unary propagation]\label{lem:unary}
Suppose an ordered source $u$ has exactly one occurrence of $a$ in each row, $a<t-1$, and $a+1$ is absent, where $t$ is the minimum target label. Let $u_+$ raise these two occurrences to $a+1$. Then
\[
 p_{u,\lambda}(q)=q\,p_{u_+,\lambda}(q).
\]
\end{lemma}
\begin{proof}
The kernel in \eqref{eq:local-standard-sequence} has exactly one Verma factor, hence is $M(u_+)$. The middle term has zero Ext to the target in every degree by exact adjunction and target annihilation. Its long exact sequence gives
\[
 \Ext^j(M(u),L(\lambda))\cong\Ext^{j-1}(M(u_+),L(\lambda))\quad(j\geq1).
\]
The degree-zero group is zero because $u\ne\lambda$ and $L(u)$ is the unique simple head of $M(u)$. These facts give the polynomial identity.
\end{proof}

\begin{theorem}[Full escape]\label{thm:full-escape}
Fix an integral target $\lambda$ of atypicality $k>0$. The following are equivalent:
\begin{enumerate}
\item $c_{\OO}(L(\lambda))=2k$;
\item for every integer $B_0$, there is an ordered source $u$ in its block with all $k$ paired labels distinct and strictly below $B_0$, and some $d\geq0$ such that
\begin{equation}\label{eq:deep-ext}
 \Ext^d_{\OO}(M(u),L(\lambda))\ne0;
\end{equation}
\item there is one such nonzero source whose $k$ paired labels are distinct and strictly below the minimum target label $t$.
\end{enumerate}
Whenever these conditions hold, $a_\lambda(j)=\Theta_\lambda(j^{k-1})$ in every sufficiently large degree.
\end{theorem}
\begin{proof}
We first prove the contrapositive of $(1)\Rightarrow(2)$. Suppose that a bound $B_0$ admits no source of the stated kind. Set $b=\min(B_0,t)$ and $a=b-k$. If a contributing source had all $k$ paired labels strictly below $a$, the $k$ destinations $b-k,\ldots,b-1$ would be vacant and would lie below every core label. Process the pairs largest first, raising them to the greatest unused destination as in Lemma~\ref{lem:packed-compression}. Every stage moves a pair; all its interior steps are unary. The branching inequalities bound the original positive coefficient by a finite sum of terminal coefficients. A branch reaching degree zero before completing its moves has zero coefficient, so at least one completed branch remains nonzero. Its pairs are distinct and below $B_0$, a contradiction.

Every contributing source therefore has at most $k-1$ paired labels below $a$. All remaining paired labels belong to the fixed finite interval $[a,B]$, where $B$ is the maximum target label. Fix their multiplicities, and suppose $q$ low pairs remain. If $q\geq1$, express their labels as $a-1-v_i$, with $v_i\geq0$. The height bound puts $\sum_i v_i$ in an interval $j+O_\lambda(1)$ of fixed width. Stars and bars bounds the choices by $O_\lambda((1+j)^{q-1})$. There are at most $|W|$ row orderings, and each coefficient is bounded by Theorem~\ref{thm:uniform-coefficient}. If $q=0$, heights and hence degrees are bounded. For $k\geq2$ it follows that $a_\lambda(j)=O_\lambda(j^{k-2})$; for $k=1$ the sequence is eventually zero. In both cases $c_{\mathfrak n}\leq k-1$, and \cite[Proposition~7.13]{CS} gives $c_{\OO}\leq2k-1$. This proves $(1)\Rightarrow(2)$; the implication $(2)\Rightarrow(3)$ is immediate.

Now assume (3), and let the singleton pair values be $\beta_1<\cdots<\beta_k<t$, with a nonzero coefficient $C_{u,\lambda}(d)$. Fix their coordinate positions and choose $C<\beta_1$. For each weak partition $0\leq v_1\leq\cdots\leq v_k$ of $N$, replace these pairs by
\[
 c_i=C-v_{k+1-i}-(k-i)\quad(1\leq i\leq k).
\]
The $c_i$ are strictly increasing and below $\beta_1$. Lower the first pair to $c_1$, then the second to $c_2$, and so on. Every destination is vacant: pairs moved earlier are below the present destination, pairs not yet moved are above its starting value, and all core labels are at least $t$. Thus each unit move is the reverse of Lemma~\ref{lem:unary}. The resulting coefficient, equal to the seed coefficient, occurs in degree $J_0+N$, where
\[
 J_0=d+\sum_i\beta_i-kC+\frac{k(k-1)}2.
\]
Distinct partitions give distinct ordered sources. Sorting weak ordered compositions has fibers of size at most $k!$, so
\begin{equation}\label{eq:cone-lower}
 a_\lambda(J_0+N)\geq\frac{C_{u,\lambda}(d)}{k!}
 \binom{N+k-1}{k-1}\qquad(N\geq0).
\end{equation}
Together with Corollary~\ref{thm:simple-upper}, this proves the asserted pointwise estimate and $A_\lambda(T)\geq cT^k$ for sufficiently large $T$.

Substituting this cumulative estimate into \eqref{eq:sparse-lower} gives
\[
 \sum_{j\in Q_N^*}p_j(L(\lambda))\geq c'N^{2k-1}.
\]
Since every $j\in Q_N^*$ equals $N+O(1)$, complexity at most $2k-1$ would make the left side $O(N^{2k-2})$. This contradiction and Corollary~\ref{thm:simple-upper} prove (1).
\end{proof}

\begin{corollary}[Finite packed-source test]\label{cor:packed-test}
Let $\mathcal T_\lambda$ be the ordered sources with the core of $\lambda$ and paired multiset
\[
 P=\{t-k,t-k+1,\ldots,t-1\}.
\]
Put $h_*=S-\sum_{v\in P}v$ and $J_*=h_*+L$. Then $|\mathcal T_\lambda|\leq|W|$, and the following conditions are equivalent:
\begin{enumerate}
\item $c_{\OO}(L(\lambda))=2k$;
\item $c_{\mathfrak n}(L(\lambda))=k$;
\item $\Ext^d(M(\tau),L(\lambda))\ne0$ for some $\tau\in\mathcal T_\lambda$ and $0\leq d\leq J_*$.
\end{enumerate}
\end{corollary}
\begin{proof}
Sharpness forces $c_{\mathfrak n}=k$ by the upper comparison. If full escape fails, the proof of Theorem~\ref{thm:full-escape} gives $c_{\mathfrak n}\leq k-1$; hence (2) forces full escape and sharpness. A packed nonzero source satisfies condition (3) of that theorem. Conversely, full escape supplies a nonzero source with all pairs below $t-k$. The largest-first compression to $P$ leaves a nonzero terminal branch. Its height is $h_*$, so its degree is at most $J_*$ by \eqref{eq:height-input}. The row multisets are fixed, proving the cardinality bound.
\end{proof}

The test involves only standard-to-simple Ext and can therefore be
computed in a sufficiently large finite alphabet by \cite[(2.10)]{CS}.
In the general proof, the condition will instead follow from the
directed comparisons and rank induction in Sections~\ref{sec:regular}--\ref{sec:induction}.

\section{A direct criterion for anti-dominant targets}\label{sec:simple-lower}
For an anti-dominant simple target, the signed quotient gives the required
nonvanishing directly. This provides an independent application of the
quotient coefficient, without the rank reduction used for general targets.

\begin{theorem}[Anti-dominant integral targets]\label{thm:antidominant-simple-lower}
Let $\lambda$ be anti-dominant and integral, with atypicality $k>0$.
Then
\[
 c_{\OO}(L(\lambda))=2k,\qquad
 c_{\mathfrak n}(L(\lambda))=k,\qquad
 a_\lambda(j)=\Theta_\lambda(j^{k-1}).
\]
The last estimate holds in every sufficiently large degree.
\end{theorem}
\begin{proof}
Write the fixed target as in \eqref{eq:decomp}, with residual core
lists $a,e$ and paired labels $b_1\leq\cdots\leq b_k$. Choose distinct
integers $c_1<\cdots<c_k$ below every target label, and let $f_c$ be the
anti-dominant tuple with the same core and paired labels $c_1,\ldots,c_k$.
The general formula in \cite[Theorem~B.2(3)]{BG} is
\[
 d_\lambda=q^{\eta_\lambda-\binom{k}{2}}
                   x_a z_{b_1}\cdots z_{b_k}y_e
\]
for an integer $\eta_\lambda$. Its additional normalization need not
vanish, but at $q=-1$ it contributes only a unit sign.
Lemma~\ref{lem:specialization} applies to this formula.

At $q=-1$, each $z_{b_i}$ is $\sum_{v\leq b_i}x_vy_v$. A term can
contribute to the PBW monomial $u_{f_c}$ only by selecting the paired
labels $c_1,\ldots,c_k$ in some order, since the residual multiplicities
are fixed. All $k!$ orders are allowed, because every $c_i$ is below
every $b_j$. As in Proposition~\ref{prop:multinomial}, the pair-reordering
sign cancels the factor $q^{-\binom{k}{2}}$, and the residual sorting
sign is independent of the selected order. Hence
\[
 \left|\left.[u_{f_c}]d_\lambda\right|_{q=-1}\right|=k!.
\]
The quotient identity \eqref{eq:quotient} and the triangle inequality give
\begin{equation}\label{eq:antidominant-nonvanishing}
                 \sum_{u\in Wf_c}p_{u,\lambda}(1)\geq k!>0.
\end{equation}
Thus some ordered source in this orbit has nonzero Ext to $L(\lambda)$.
Its paired labels are distinct and below the minimum target label.
Theorem~\ref{thm:full-escape} proves sharpness and the pointwise estimate;
\cite[Proposition~7.13]{CS} and the column upper bound give
$c_{\mathfrak n}(L(\lambda))=k$.
\end{proof}

For $k=0$, the typical result gives complexity zero.

\section{Directed comparisons and even-regular targets}\label{sec:regular}
Although twisting need not preserve simplicity, semisimplicity of the
Jantzen middle yields a comparison in one direction between the
complexities of the source and its star-action target.

A simple is $s$-free if the negative root vector for $s$ acts
injectively on it. In the distinguished shifted labels, a simple is free for a left adjacent reflection when $f_i\leq f_{i+1}$, and for a right adjacent reflection when $f_{m+j}\geq f_{m+j+1}$; equality is allowed. These are the free/finite criteria of \cite[Lemma~2.1]{CM}, since each relevant root is simple for the distinguished Borel. The reverse strict inequalities give finite root strings. For an even simple reflection $s$, write $U_s(\lambda)=\operatorname{rad}T_sL(\lambda)$. We use \cite[Theorem~6.10]{C}: this module is semisimple for integral $\gl(m|n)$ highest weights. If $L(\lambda)$ is $s$-free, \cite[Theorem~5.12]{CM} gives $\LL T_sL(\lambda)=T_sL(\lambda)$ in degree zero and
\[
 0\longrightarrow U_s(\lambda)\longrightarrow T_sL(\lambda)
       \longrightarrow L(\lambda)\longrightarrow0,
\]
where $U_s(\lambda)$ is $s$-finite and the head is the only $s$-free composition factor, with multiplicity one.

An allowed star action at $s$ is obtained by choosing a Borel with the same even part in which the root of $s$ is simple, expressing $L(\lambda)$ by its highest weight for that Borel, applying the dot reflection defined by that Borel's Weyl vector, and returning the resulting simple to the original highest-weight labelling \cite[Section~8]{CM}.

\begin{lemma}[Directed comparison]\label{lem:star-comparison}
Suppose $L(\lambda)$ is integral and $s$-free. For every star action allowed in \cite[Section~8]{CM},
\[
 c_{\OO}(L(s*\lambda))\leq c_{\OO}(L(\lambda)).
\]
In particular this holds with $s*\lambda=s\cdot\lambda$ for the distinguished Borel.
\end{lemma}
\begin{proof}
Proposition~\ref{prop:transfer} gives $c_{\OO}(T_sL(\lambda))=c_{\OO}(L(\lambda))$. The displayed short exact sequence and \cite[Lemma~7.2]{CS} bound $c_{\OO}(U_s(\lambda))$ by the same number. By \cite[Lemma~8.3]{CM}, $L(s*\lambda)$ is a composition factor of $T_sL(\lambda)$. If it differs from the head, it is a direct summand of the semisimple $U_s(\lambda)$, so its complexity is no larger. If it equals the head, the assertion is immediate. Choosing the original distinguished Borel at every simple root makes the star action equal to the dot action, as explained immediately before that cited lemma.
\end{proof}

\begin{theorem}[Even-regular integral simples]\label{thm:regular-simple}
If an integral target $\lambda$ is even regular, meaning that the labels in each parity row are pairwise distinct, then for $k=\atyp(\lambda)\geq1$,
\[
 c_{\OO}(L(\lambda))=2k,\qquad c_{\mathfrak n}(L(\lambda))=k.
\]
\end{theorem}
\begin{proof}
Sort the left row into strictly decreasing order and the right row into strictly increasing order by upward adjacent dot reflections. Every step has $s\cdot\mu>\mu$, and its source simple is $s$-free. Lemma~\ref{lem:star-comparison} therefore gives
\[
 c_{\OO}(L(\lambda))\geq c_{\OO}(L(\lambda^+)),
\]
where $\lambda^+$ is the strictly dominant member of its even Weyl orbit. Its simple module is finite dimensional. Atypicality is unchanged, and \cite[Proposition~7.14]{CS} gives $c_{\OO}(L(\lambda^+))\geq2k$. The general upper bound proves equality; \cite[Proposition~7.13]{CS} then gives $c_{\mathfrak n}=k$.
\end{proof}

\section{Removing a pure boundary core}\label{sec:levi}

By Theorem~\ref{thm:full-escape}, a sharp target in smaller rank has
nonzero Ext sources with arbitrarily low paired labels. To add back a pure
core label, we transport these Ext groups through the highest eigenspace
of a central element of a Levi subalgebra. By keeping the deleted
coordinate fixed in the lifted source and target, we can arrange that
both lie at the same highest $H$-value. It is nonvanishing of Ext that
lifts, rather than an equality of the complexities of the two simples.

\begin{proposition}[Highest-Levi-layer Ext]\label{lem:top-levi}
Let $\mathfrak b$ have the fixed even part, and let
$\mathfrak p=\mathfrak l\oplus\mathfrak u$ be a standard parabolic containing $\mathfrak b$, with the common Cartan $\mathfrak h\subset\mathfrak l$.
Suppose an even element $H\in\mathfrak z(\mathfrak l)$ is zero on
Levi roots and takes strictly positive integral values on the roots
of $\mathfrak u$. For two weights in the integral weight lattice with
$\kappa(H)=\lambda(H)=c$, one has, for every $d\ge0$,
\begin{equation}\label{eq:top-levi}
 \Ext^d_{\OO(\mathfrak g)}
 (M_{\mathfrak b}(\kappa),L_{\mathfrak b}(\lambda))
 \cong
 \Ext^d_{\OO(\mathfrak l)}
 (M_{\mathfrak b\cap\mathfrak l}(\kappa),
  L_{\mathfrak b\cap\mathfrak l}(\lambda)).
\end{equation}
The source and target on the right inherit their respective highest-line
parities from the ambient modules. We use even morphisms on both sides.
\end{proposition}
\begin{proof}
Write $\mathfrak n$ for the nilradical of the chosen Borel and
$\mathfrak n_{\mathfrak l}=\mathfrak n\cap\mathfrak l$.  Let
$\C_\kappa$ carry the parity of the chosen highest line.  For $Y\in\OO$
the cochain complex computing
$\Ext^\bullet_{\OO}(M_{\mathfrak b}(\kappa),Y)$ has terms
\[
 C^d_{\mathfrak b}(\kappa,Y)
 =\Hom^{\bar0}_{\mathfrak h}
       (\Lambda^d_{\!s}\mathfrak n\otimes\C_\kappa,Y),
\]
where $\Lambda_{\!s}$ denotes the super exterior algebra.  This description follows from extension fullness of $\OO$ in the category
of finitely generated weight modules \cite[Theorem~25(i)]{CMExt}. The category $\OO$ depends only on the
even Borel \cite[Section~2.2]{CS}. Inducing the
relative Chevalley--Eilenberg resolution of $\C_\kappa$ for $(\mathfrak b,\mathfrak h)$ from $\mathfrak b$ to $\g$ is exact by PBW. Its degree-$d$ term is induced from the
finite-dimensional $\mathfrak h$-module
$\Lambda^d_{\!s}\mathfrak n\otimes\C_\kappa$ and is projective
among weight modules, since restriction to the Cartan and taking
weight spaces are exact. Applying even Hom and adjunction gives
the displayed complex, recovering \cite[(2.6)]{CS}.
For a Levi that is a direct sum of general linear factors, the same
extension-fullness argument applies. Indeed, a projective in its
category $\OO$ is a summand of a module induced from a projective in
the ordinary category $\OO$ for the even part. A projective surjection onto its restriction induces a split surjection onto the original projective by adjunction. Such induced modules are acyclic for
higher Ext in weight modules against objects of $\OO$, by exact induction and restriction, their derived adjunction, and ordinary extension fullness
\cite[Theorem~9(i)]{CMExt} in the reductive even part, computed at
each central weight. Resolving in $\OO$ therefore gives the ambient
weight-module Ext. On the integral lattice, consistent parity and its
reversal form direct summands, since the parity change along a root is
its root parity.

Take $Y=L_{\mathfrak b}(\lambda)$ and $Y_c=Y_{H=c}$.
All $H$-eigenvalues of $Y$ lie in $c-\Z_{\ge0}$.
A wedge monomial with an argument from $\mathfrak u$ has strictly
positive $H$-weight $h$, so an $\mathfrak h$-map must send its tensor
product with $\C_\kappa$ to $Y_{H=c+h}=0$. A monomial of Levi
arguments has $H$-weight zero and maps to $Y_c$. Restriction to
$\mathfrak n_{\mathfrak l}$ and extension by zero thus identify the
two cochain spaces in every degree. Restriction commutes with the
differential since $\mathfrak n_{\mathfrak l}$ is a subalgebra and
$Y_c$ is an $\mathfrak l$-module.

The nilradical $\mathfrak u$ kills $Y_c$. For any nonzero Levi
submodule $N\subseteq Y_c$, PBW gives
$(U(\g)N)_{H=c}=N$, as every negative root outside the Levi strictly
lowers the $H$-value. Simplicity of $Y$ gives $N=Y_c$.
Consequently $Y_c=L_{\mathfrak b\cap\mathfrak l}(\lambda)$ with its
inherited highest line. Taking cohomology in the identified even
cochain complexes proves \eqref{eq:top-levi}.
\end{proof}

We use words in the identities $E_1,\ldots,E_m,O_1,\ldots,O_n$ to
specify Borels with fixed even part. The identities record coordinate
positions, not the numerical labels. Changing the word changes the
highest-weight labelling of a given simple, not the simple itself.
If $\rho_{\mathfrak b}$ is the
half-sum of positive even roots minus the half-sum of positive odd
roots, the shift for an auxiliary Borel is
\[
 \delta_{\mathfrak b}
 =\rho_{\mathfrak b}+(\delta-\rho_{\mathrm{dist}}).
\]
Thus its labels are the pairings of
$\lambda_{\mathfrak b}+\delta_{\mathfrak b}$ with the same coordinate
vectors as above. Relative to these Borel-dependent shifted labels,
an odd crossing $EO\to OE$ increases both labels by one exactly when
they are equal; its inverse $OE\to EO$ decreases both by one exactly
when they are equal. Unequal labels do not change. These are the
odd-reflection rules for simples \cite[Lemma 2.3]{CM}. At an unequal,
or typical, crossing the corresponding Verma modules are also
isomorphic. To see this, if $v$ is the old highest vector and $\alpha$
is the odd simple root, the new highest vector is $f_\alpha v$.
The nonzero scalar in $e_\alpha f_\alpha v$ recovers $v$, and the PBW
characters agree. Thus the induced surjection of Verma modules is an
isomorphism. Highest-line parity is transported with this isomorphism.

\begin{proposition}[Pure boundary deletion]\label{prop:deletion}
Let $f$ have atypicality $k>0$. Either of the following operations
produces a smaller-rank target $f^-$ with the same atypicality.
\begin{enumerate}
\item If the last left label $c$ does not occur on the right, delete
that position. The remaining shifted labels do not change.
\item If the first right label $c$ does not occur on the left, delete
that position and subtract one from every remaining shifted label.
\end{enumerate}
If $f^-$ is sharp, then $f$ is sharp.
\end{proposition}
\begin{proof}
Deleting a pure label removes one core entry and no pair, so it preserves
$k$. We compare the shifted labels in the two Levi subalgebras.

For the last left position, move $O_1,\ldots,O_n$, in that order,
immediately before $E_m$. The resulting Borel is
\[
 E_1\cdots E_{m-1}O_1\cdots O_nE_m,
\]
with Levi $\gl(m-1|n)\oplus\gl(1)$. Every target crossing is typical,
so its shifted labels remain fixed. The Borel shift on each odd
coordinate decreases by one, exactly matching the distinguished shift
in rank $(m-1|n)$; the active even shift is unchanged. Thus the active
labels are precisely those obtained by deleting $c$.

For the first right position, move $O_1$ left across all even identities.
This gives
\[
 O_1E_1\cdots E_mO_2\cdots O_n,
\]
with Levi $\gl(1)\oplus\gl(m|n-1)$. Again all target crossings are
typical. The active even coefficients of the Borel shift increase by
one. On comparing with the smaller distinguished shift, the active left
labels decrease by one; reindexing the remaining odd identities gives
the same decrease on their labels. This is the second stated formula.

In either case fix the actual highest weight on the one-dimensional
spectator factor to be that of the target. By sharpness of $f^-$ and
Theorem~\ref{thm:full-escape}, choose a nonzero smaller-rank Ext source whose $k$
paired labels are distinct and below an arbitrarily prescribed bound.
Its signed core is that of $f^-$. Undo the stated common shift, if
present, and add back the spectator. The opposite residual core contains
no $c$, and the pairs can be chosen below $c$ and any required shifted
bound. Thus the source also has only typical crossings along this Borel path,
and the corresponding Verma modules are isomorphic.

For the first Levi arrangement take $H=1$ on the active block and
$H=0$ on the spectator; for the second take $H=1$ on the spectator
and $H=0$ on the active block. The cross-block positive roots have
$H$-value one. Source and target have the same highest $H$-value:
the spectator weights agree, and the active weights are in the same
smaller-rank block, so they have the same value on the active identity
matrix. Proposition~\ref{lem:top-levi} now identifies the lifted Ext group
with the smaller-rank one. The common $\gl(1)$ factor contributes
only degree-zero Hom, so there is no degree shift. Every typical odd crossing changes the highest-line parity once in
both modules. At a fixed spectator weight, the ambient parity rule
restricts to the active rule plus a constant, equal to zero for an even
spectator, and its diagonal weight modulo two for an odd spectator.
The spectator weights agree, so both parities are shifted together
and the resulting degree-$d$ Ext spaces agree.

Adding the spectator restores the original signed core and creates no
new pair. Since the smaller pairs were chosen arbitrarily low, the
lifted sources satisfy \eqref{eq:deep-ext} for every bound. Theorem~\ref{thm:full-escape} gives sharpness of $f$.
\end{proof}

\section{Extremal translation functors}\label{sec:extremal}

We use the extremal translation along a crystal string to compare
complexities of singular simples.

Let $U$ be the natural module and put $\alpha_i=e_i-e_{i+1}$.
On the block with signed core $\gamma$, let $E_i$ be tensoring with
$U^*$ followed by projection to $\gamma+\alpha_i$, and let $F_i$ be
tensoring with $U$ followed by projection to $\gamma-\alpha_i$.
For the \emph{simple dual crystal}, form a signature by reading the left row and then the right row, each in coordinate order, as follows:
\[
\begin{array}{c|cc}
 & - & +\\ \hline
\text{left label} & i+1 & i\\
\text{right label} & i & i+1
\end{array}
\]
Ignore all other labels and cancel $-+$ pairs until none remain.
Write $\varepsilon_i(f)$ and $\varphi_i(f)$ for the remaining numbers
of minus and plus signs. The operator $\widetilde e_i$ acts on the
leftmost remaining minus: it lowers a left $i+1$ to $i$, or raises a
right $i$ to $i+1$. The operator $\widetilde f_i$ acts on the rightmost
remaining plus by the reverse changes. These are the crystal operators on simple labels.

The weight labels of Coulembier and Musson are obtained by adding $m$
to every entry of $f$, since the shift in their integral labels differs from ours by
$m(\sum_r\varepsilon_r-\sum_s\delta_s)$. Their color $i+m$ consequently
gives the signature above, with the same reading order and cancellation
rule. Their functors are the projections of tensoring with $U^*$ and
$U$, respectively \cite[Sections~2.1--2.2]{CMus}. In the chosen parity component, an odd coordinate of a tensor
weight changes the right coordinate sum by one modulo two, and an even
coordinate leaves it unchanged.

\begin{lemma}[Block projections and Casimir eigenspaces]\label{lem:translation-colors}
On the integral category, $F_i$ is the generalized $(i+1)$-eigenspace functor $\mathsf F_{i+1}$ of the tensor Casimir on $-\otimes U$. Its adjoint $E_i$ is the functor $\mathsf E_{i+1}$ of the same color.
\end{lemma}
\begin{proof}
Write
$\mathsf F_j,\mathsf E_j$ for the functors in the ungraded action \cite[Theorem~3.10]{BLW}, taking each
part of the parabolic composition to be one.
The parity rule in \cite[Definition~3.1]{BLW} agrees with ours. For the distinguished Borel, the
shift in \cite[(3.2)--(3.3)]{BLW} is
$\rho_{\rm BLW}=\delta+\sum_a\varepsilon_a-\sum_b\delta_b$.
Thus every shifted entry in BLW equals our entry plus one.
By \cite[(3.10) and the proof of Theorem~3.10]{BLW}, the tensor
Casimir on a Verma section of $M(f)\otimes U$ has eigenvalue $j$
given by $j=f_a+1-p_a$, where $a$ is the changed coordinate and $p_a$ is its parity. Hence $\mathsf F_{i+1}M(f)$ has precisely the
Verma sections obtained by changing a left $i$ to $i+1$ or a right
$i+1$ to $i$. All these sections belong to the block
$\gamma(f)-\alpha_i$. Exactness gives the same block containment for
$\mathsf F_{i+1}L(f)$, a quotient of $\mathsf F_{i+1}M(f)$,
and then for every finite-length object of the source block.
The tensor functor $-\otimes U$ is the direct sum of its generalized
Casimir eigenspace functors $\mathsf F_j$. Since the cores
$\gamma-\alpha_h$ are distinct as $h$ varies, projection to
$\gamma-\alpha_i$ selects exactly $\mathsf F_{i+1}$. Thus
$F_i\simeq\mathsf F_{i+1}$ on each source block. Taking right
adjoints identifies $E_i\simeq\mathsf E_{i+1}$, using the biadjunction of the BLW color functors \cite[Section~2.4]{BLW}. Indeed, the
right adjoint of each projected tensor functor is tensoring with
$U^*$ and projecting back to the source block.
\end{proof}

\begin{proposition}[Extremal translation images]\label{prop:extremal}
For $r=\varepsilon_i(f)$ and $t=\varphi_i(f)$ the ordinary,
undivided translation powers satisfy
\begin{align}
 E_i^rL(f)&\cong L(\widetilde e_i^rf)^{\oplus r!},
 &E_i^{r+1}L(f)&=0,\label{eq:extremal-e}\\
 F_i^tL(f)&\cong L(\widetilde f_i^tf)^{\oplus t!},
 &F_i^{t+1}L(f)&=0.\label{eq:extremal-f}
\end{align}
The zeroth powers are interpreted as the identity functor. In particular,
\begin{equation}\label{eq:extremal-complexity}
 c_{\OO}(L(\widetilde e_i^rf))\le c_{\OO}(L(f)),\qquad
 c_{\OO}(L(\widetilde f_i^tf))\le c_{\OO}(L(f)).
\end{equation}
\end{proposition}
\begin{proof}
By \cite[Theorem~2.1 and Corollary~2.2]{CMus}, for $r>0$ the
object $E_i^rL(f)$ is a nonzero direct sum of copies of
$L(\widetilde e_i^r f)$, and $E_i^{r+1}L(f)=0$.
By Lemma~\ref{lem:translation-colors}, $E_i$ belongs to the categorical action at BLW color $i+1$. In this
ungraded $\mathfrak{sl}_2$-categorification,
$E_i^r\simeq (E_i^{(r)})^{\oplus r!}$ by
\cite[Lemma~5.13]{CR}, and $E_i^{(r)}L(f)$ is simple by
\cite[Proposition~5.20(a)]{CR}. This gives the multiplicity $r!$.
Interchanging $E_i$ and $F_i$ proves the assertion for $t>0$.
For a string of length zero the identity functor gives multiplicity
$0!=1$, and the first power vanishes by \cite[Theorem~2.1]{CMus}.
Finally, tensoring with a
finite-dimensional module and taking a block summand do not increase
complexity \cite[Proposition~7.4]{CS}. The complexity of a finite
nonzero direct sum of copies of a module is that of the module,
which proves \eqref{eq:extremal-complexity}.
\end{proof}

\section{Splitting a repeated balanced label}\label{sec:splitting}

Sort the left row into weakly decreasing order by exchanging adjacent
labels $x<y$, and the right row into weakly increasing order by exchanging
$x>y$. For a left
adjacent root the highest-weight coroot value is $x-y-1$, and for a
right adjacent root it is $-x+y-1$. Each indicated source is therefore
free by \cite[Lemma 2.1]{CM}. Lemma~\ref{lem:star-comparison} shows that each step
does not increase complexity. Inversion counting shows that sorting terminates; the comparison is
in the indicated direction only.

We now separate a repeated pair by moving it to a vacant lower label,
leaving all other multiplicities unchanged. The construction first
relabels a simple in an auxiliary Borel, performs star steps there,
and relabels the resulting simple back. Only the star steps change
the module; the odd crossings compute the two relabellings.

\begin{lemma}[Successive star steps in a fixed even run]\label{lem:fixed-star-run}
Let $\mathfrak b'$ be a Borel with the distinguished even part in which
$E_a,\ldots,E_b$ are consecutive in the full word. In the
$\mathfrak b'$-shifted tuple of an integral simple, take any specified
sequence of adjacent interchanges within this run such that the
\emph{current} entries at each interchange satisfy $x\leq y$ from left
to right. Relabel the final tuple back to the distinguished Borel.
It is obtained from the original distinguished simple by successive
star steps for a single star action map. The source of each step is
free for its own root, and complexity does not increase at any step.
\end{lemma}
\begin{proof}
Set $\alpha_i=\varepsilon_i-\varepsilon_{i+1}$ for $a\leq i<b$.
Assign $\mathfrak b'$ to all these roots and the distinguished Borel
to every remaining even simple root. Each assigned root is simple in
its assigned full Borel, as required by \cite[Definition~8.1]{CM}.
Let $\Phi$ send the distinguished highest weight of a simple to its
$\mathfrak b'$-highest weight, transporting the parity of the line.
Write $i_j$ for the index of the $j$th interchange and $\xi_j$ for
the $\mathfrak b'$-weight read from the prescribed tuple after that
interchange. We construct distinguished weights $\mu_j$ with
$\Phi(\mu_j)=\xi_j$. This holds by definition for the initial weight
$\mu_0$. Suppose it holds at $j-1$ and put $i=i_j$. At the two
current positions the shifted entries are $x\le y$. Adjacency in
the full word gives $\rho_{\mathfrak b'}(\alpha_i^\vee)=1$.
The difference $\delta_{\mathfrak b'}-\rho_{\mathfrak b'}$ is a
multiple of the supertrace weight and vanishes on this coroot. Hence
\[
  \xi_{j-1}(\alpha_i^\vee)=x-y-1\le-1.
\]
By the highest-weight $\mathfrak{sl}_2$ criterion and
\cite[Lemma~2.1]{CM}, the negative root vector acts injectively on
this simple. Relabelling gives the same root action on $L(\mu_{j-1})$.
Define $\mu_j=s_i*\mu_{j-1}$ using the star map fixed above.
Definition~8.1 of \cite{CM} gives
\[
  \Phi(\mu_j)
    =s_i(\xi_{j-1}+\rho_{\mathfrak b'})-\rho_{\mathfrak b'}
    =\xi_j ,
\]
since the reflection interchanges precisely those two shifted entries.
Lemma~\ref{lem:star-comparison} now bounds the complexity at $\mu_j$
by the complexity at $\mu_{j-1}$. This proves the induction, including
$x=y$, when the reflection fixes the auxiliary highest weight. Only the specified sequence of star generators is used, so no braid or
commutation relation is needed.
\end{proof}

\begin{lemma}[Balanced lower-tail splitting]\label{lem:splitting}
Suppose the left row is weakly decreasing and the right row is weakly
increasing. Let $c$ satisfy $a_c\ge2$, and suppose that for every
$t<c$,
\begin{equation}\label{eq:lower-tail}
 \gamma_t=0,\qquad a_t\in\{0,1\}.
\end{equation}
Then a finite sequence of allowed $s$-free star steps replaces one
occurrence of $c$ in each row by a common label $x<c$ absent from the
whole original tuple. All other row multiplicities remain unchanged.
In particular, the signed core and atypicality are preserved, and
complexity does not increase. One may sort the resulting rows again
with the same complexity direction.
\end{lemma}
\begin{proof}
Let $D$ be the set of labels below $c$, and write
\[
 S=D\cup\{c\}=\{s_1<\cdots<s_r=c\}.
\]
Choose the even tail consisting of the last two occurrences of $c$
and all lower left labels, and choose the odd prefix consisting of
all lower right labels and the first occurrence of $c$. Their label
sequences are
\[
 (c,s_r,\ldots,s_1),\qquad(s_1,\ldots,s_r).
\]
All other labels are at least $c$. Move this odd prefix, in its identity
order, immediately before the selected even tail. Sort the even tail
in the auxiliary Borel and then reverse the odd crossings. We compute
the resulting labels in three steps.

\smallskip\noindent\emph{The forward crossings.}
Set $A_0=S$. At stage $i$, let $t_i$ be the first vacant integer
strictly greater than $s_i$ in $A_{i-1}$, and set
\begin{equation}\label{eq:vacancy-forward}
 A_i=(A_{i-1}\setminus\{s_i\})\cup\{t_i\}.
\end{equation}
The interval $[s_i,t_i-1]$ is occupied. Passing the odd label $s_i$
left across the descending even row $A_{i-1}$ meets this interval
in increasing order and raises its entries by one. It removes $s_i$,
inserts $t_i$, and leaves that row descending; the odd label becomes
$t_i$. The extra leading even label $c$ does not change, since $t_i\ne c$:
before the final stage $c$ is occupied in $A_{i-1}$, while at the
final stage $s_i=c<t_i$.

Every $t_i$ lies outside $S$, since at stage $i$ every original element
of $S$ at least $s_i$ still belongs to $A_{i-1}$. Furthermore,
$t_i>t_{i-1}$. If $s_i>t_{i-1}$ this is immediate. Otherwise the
preceding insertion has filled the interval from $s_{i-1}+1$ through
$t_{i-1}$, so $[s_i,t_{i-1}]$ is occupied before stage $i$.
Consequently
\[
 T=A_r=\{t_1<\cdots<t_r\},\qquad T\cap S=\varnothing,
 \qquad t_r>c.
\]
The forward crossings therefore give even labels
$(c,t_r,\ldots,t_1)$ and odd labels $(t_1,\ldots,t_r)$.

\smallskip\noindent\emph{The $s$-free sorting.}
In identity notation the distinguished and auxiliary words are
\[
 H_E E_a\cdots E_m O_1\cdots O_r H_O
 \quad\hbox{and}\quad H_E O_1\cdots O_r E_a\cdots E_m H_O,
\]
respectively. Put $h=\#\{i:t_i>c\}$. In the auxiliary even run
$(c,t_r,\ldots,t_1)$, move $c$ to the right by $h$ positions. Just
before exchange $j$, $1\leq j\leq h$, the first $j-1$ positions
contain $t_r,\ldots,t_{r-j+2}$ and the next two contain
$c<t_{r-j+1}$. The root of this step is
$\varepsilon_{a+j-1}-\varepsilon_{a+j}$.
Lemma~\ref{lem:fixed-star-run} applies throughout, with this single
auxiliary Borel. The rest of the run was already descending.
To recover the distinguished labels, reverse the forward odd
reflections: pass $O_r,\ldots,O_1$, in that order, across
$E_a,\ldots,E_m$. No outside identity participates.

\smallskip\noindent\emph{An inverse vacancy rule.}
Let $A$ be a finite set in descending order and let an odd label
$t\in A$ pass right across it. If
\[
 v=\max\{z\in\Z:z<t,\ z\notin A\},
\]
then the occupied interval $[v+1,t]$ is met on equality in descending
order and each of its labels decreases by one. The output odd label
is $v$, and the even set becomes $(A\setminus\{t\})\cup\{v\}$,
still in descending order. In particular, $A_i$ contains
$[s_i+1,t_i]$ and omits $s_i$, so returning the odd label $t_i$
through $A_i$ alone would return $s_i$ and restore $A_{i-1}$.

\smallskip\noindent\emph{The extra label.}
After sorting, the even set is $A_r\cup\{c\}$. At inverse stage $i$
maintain it as
\[
 A_i\cup\{z_i\},\qquad z_i\notin A_i,
\]
with incoming odd label $t_i$; initially $z_r=c$.
If $z_i\ne s_i$, the vacancy $s_i$ remains. The extra label cannot
lie in $[s_i+1,t_i]$, which is already occupied in $A_i$.
The inverse rule returns odd label $s_i$ and even set
$A_{i-1}\cup\{z_i\}$; put $z_{i-1}=z_i$.

If $z_i=s_i$, that vacancy is filled. Let $y<s_i$ be the greatest
integer missing from $A_i\cup\{s_i\}$. The first vacancy below
$t_i$ is now $y$. The odd label becomes $y$, and the even set becomes
\[
 ((A_i\cup\{s_i\})\setminus\{t_i\})\cup\{y\}
       =A_{i-1}\cup\{y\}.
\]
Put $z_{i-1}=y$. In either case the new extra label is absent from
$A_{i-1}$, proving the induction. The first stage has $z_r=s_r=c$,
so this label strictly decreases then and never increases afterward.
Its final value $x=z_0$ satisfies $x<c$ and $x\notin S$.

At a stage with $z_i\ne s_i$, the returned odd label is the original
$s_i$. At a stage with $z_i=s_i$, that original label is replaced
by the next extra label $z_{i-1}$. The successive replacements telescope,
since the extra label strictly decreases whenever it changes. Thus the
final odd multiset is $(S\setminus\{c\})\cup\{x\}$ and the final
even set is $S\cup\{x\}$. Compared with the original selected
multisets, this replaces one $c$ in each parity by $x$ and leaves all
other multiplicities unchanged. All outside labels are at least $c$,
so $x$ was absent from the entire original tuple. Complexity does not increase under these $s$-free star steps, nor under
subsequent sorting in the distinguished Borel.
\end{proof}

\paragraph{Three successive star steps.}
Take $f=(2,2,1,0\mid0,1,2,2)$ and $c=2$. Here
$S=\{0,1,2\}$ and $T=\{3,4,5\}$. Moving the first three odd
identities to the left produces the auxiliary even row $(2,5,4,3)$.
The successive auxiliary rows and the distinguished labels of the same
simples are
\[
\begin{array}{c|c}
 \text{auxiliary even row}&\text{distinguished tuple}\\ \hline
 (2,5,4,3)&(2,2,1,0\mid0,1,2,2)\\
 (5,2,4,3)&(2,1,2,0\mid0,1,2,2)\\
 (5,4,2,3)&(2,1,0,2\mid0,1,2,2)\\
 (5,4,3,2)&(2,1,0,-1\mid-1,0,1,2).
\end{array}
\]
The three auxiliary coroot values are $-4,-3,-2$. The first
distinguished tuple has equal entries at its first two even positions,
yet the first star step changes the simple. The final tuple contains
the new pair at $-1$.

\begin{corollary}\label{cor:empty-core}
Every integral target with empty core
and positive atypicality is sharp.
\end{corollary}
\begin{proof}
Sort both rows. Their multisets coincide. If a label is repeated, take
the smallest repeated label $c$. Every smaller label satisfies
\eqref{eq:lower-tail}, so Lemma~\ref{lem:splitting} applies. The
nonnegative integer
\begin{equation}\label{eq:pair-excess}
 \Delta(f)=\sum_t(a_t-1)_+
\end{equation}
decreases by exactly one: the multiplicity of $c$ decreases by one,
it remains positive, and $x$ is new. Sort again and repeat.
After finitely many steps both rows are regular. The endpoint is sharp
by Theorem~\ref{thm:regular-simple}, and its complexity is at most the original one.
The upper bound Corollary~\ref{thm:simple-upper} gives equality.
\end{proof}

For a nonempty core with lowest label $C$, the same argument applies
only below $C$. Choosing the smallest repeated label there decreases
\[
 \Delta_{<C}(f)=\sum_{t<C}(a_t-1)_+
\]
by one and leaves all core labels, as well as all multiplicities at or
above $C$, unchanged. After finitely many steps the region below $C$ consists of distinct
balanced pairs, regardless of repetitions at or above $C$.

\section{Moving and deleting the lowest core}\label{sec:induction}

Assume the left row is weakly decreasing and the right row weakly
increasing. Let $c$ be the smallest label with $\gamma_c\ne0$ (not
necessarily the smallest label of the tuple). After the preceding
splitting procedure, every lower label is a distinct balanced pair
or is absent. In particular
\[
 l_{c-1}=r_{c-1}=h\in\{0,1\}.
\]
The extremal string for color $i=c-1$ moves the lowest core group down
by one without changing atypicality.

\begin{lemma}[One-step descent of the lowest core]\label{lem:core-step}
Suppose $c$ is the lowest core label, all lower pairs are distinct, and
the rows are sorted. Let $p=|\gamma_c|>0$.
If $\gamma_c=p$, then $\varepsilon_{c-1}(f)=p$ and
$\varphi_{c-1}(f)=0$, and the endpoint
$g=\widetilde e_{c-1}^pf$ has signed core
\[
 \gamma(g)=\gamma(f)-pe_c+pe_{c-1}.
\]
If $\gamma_c=-p$, then $\varepsilon_{c-1}(f)=0$ and
$\varphi_{c-1}(f)=p$, and $g=\widetilde f_{c-1}^pf$ has signed core
\[
 \gamma(g)=\gamma(f)+pe_c-pe_{c-1}.
\]
In both cases all other label multiplicities outside $\{c-1,c\}$
are unchanged, atypicality is preserved, the region below $c-1$ still
consists of distinct balanced pairs, and
$c_{\OO}(L(g))\le c_{\OO}(L(f))$. Sorting $g$ preserves these conclusions.
\end{lemma}
\begin{proof}
For positive core write $l_c=p+q$ and $r_c=q$, where $q\ge0$ is
arbitrary. In sorted order the complete nonzero signature is
\begin{equation}\label{eq:positive-signature}
 -^{p+q}+^h-^h+^q.
\end{equation}
For $h=0$, cancel the $q$ pairs to leave $-^p$. For $h=1$, cancel
the last minus in the first group with the following plus, and then
cancel against the final $q$ plus signs. Again only $-^p$ remains.
Following the leftmost remaining minus at each successive step gives
\begin{equation}\label{eq:positive-endpoints}
\begin{array}{c|c}
\text{condition}&(l'_c,l'_{c-1};r'_c,r'_{c-1})\\ \hline
 h=0 &(q,p;q,0)\\
 h=1,\ q=0 &(1,p;1,0)\\
 h=1,\ q\ge1 &(q,p+1;q,1).
\end{array}
\end{equation}
In the first and third rows the $p$ moves lower $p$ left labels $c$.
In the second row the first $p-1$ moves lower left labels, and the
last move raises the right $c-1$ to $c$. When $p=1$ only that last
move occurs. The signed-core change in each row is $-pe_c+pe_{c-1}$.

For negative core write $l_c=q$ and $r_c=p+q$. The complete signature is
\begin{equation}\label{eq:negative-signature}
 -^q+^h-^h+^{p+q}.
\end{equation}
For $h=0$ cancellation leaves $+^p$. For $h=1$ and $q\ge1$, cancel
one minus from the first group with the following plus and then
cancel the remaining $q$ minus signs against the last group. For
$h=1,q=0$, the signature is $+-+^p$, and cancelling the middle $-+$
also leaves $+^p$. The rightmost remaining plus rule gives
\begin{equation}\label{eq:negative-endpoints}
\begin{array}{c|c}
\text{condition}&(l'_c,l'_{c-1};r'_c,r'_{c-1})\\ \hline
 h=0 &(q,0;q,p)\\
 h=1,\ q=0 &(1,0;1,p)\\
 h=1,\ q\ge1 &(q,1;q,p+1).
\end{array}
\end{equation}
Here the first and third rows lower $p$ right labels $c$.
The second lowers $p-1$ right labels and then raises the left $c-1$
to $c$; again this last move is the only move when $p=1$.
The signed-core change in each row is $pe_c-pe_{c-1}$.

Both tables preserve $m+n$ and $\sum_t|\gamma_t|$, so
\eqref{eq:invariants} proves that $k$ is unchanged. No label below
$c-1$ moves. Proposition~\ref{prop:extremal} gives the complexity
inequality for the extremal power $E_{c-1}^p$ or $F_{c-1}^p$.
Finally the directed sorting operations preserve all multiplicities
and do not increase complexity.
\end{proof}

\paragraph{Why an opposite-parity move can occur.}
Take $f=(1,0\mid 0)$, with atypicality $k=1$ and lowest signed core
$\gamma_1=1$. The value $0$ is already a balanced pair. Its reduced
dual $0$-signature consists of a single minus on the right, and hence
$\widetilde e_0 f=(1,0\mid 1)$. The move raises an \emph{odd} label
from $0$ to $1$ instead of lowering the unmatched even label.
Nevertheless the signed core moves from $1$ to $0$, while $k$ stays
one. This is the $h=1,q=0,p=1$ endpoint in
\eqref{eq:positive-endpoints}.

Thus the second rows of the tables record the change in paired labels,
not just the change in the signed core.

\subsection{A complete singular reduction}\label{subsec:worked-reduction}
Consider the sorted target
\[
 f_0=(2,0,0\mid0,0)\quad\text{in }\gl(3|2).
\]
It has atypicality two, a repeated paired label at $0$, and signed core
$e_2$. Splitting the pair at $0$ by Lemma~\ref{lem:splitting} and sorting
gives $f_1=(2,0,-1\mid-1,0)$. The lowest label is now $-1$, so the
fixed vacant threshold in the induction is $b=-2$.
The subsequent steps are shown below; the entries of $\gamma$ describe
the unmatched core, not the identity of an entry being moved.
\begin{center}
\small
\begin{tabular}{@{}clll@{}}
\toprule
Stage & Sorted target & Signed core & Operation from previous stage\\
\midrule
$0$ & $(2,0,0\mid0,0)$ & $e_2$ & Initial target\\
$1$ & $(2,0,-1\mid-1,0)$ & $e_2$ & Split the repeated pair\\
$2$ & $(1,0,-1\mid-1,0)$ & $e_1$ & $E_1$\\
$3$ & $(1,0,-1\mid-1,1)$ & $e_0$ & $E_0$\\
$4$ & $(1,0,-1\mid0,1)$ & $e_{-1}$ & $E_{-1}$\\
$5$ & $(1,0,-2\mid0,1)$ & $e_{-2}$ & $E_{-2}$\\
\bottomrule
\end{tabular}
\end{center}
Each displayed translation is extremal with string length one. Thus it
sends the preceding simple to the displayed simple, by
Proposition~\ref{prop:extremal}. The steps $2\to3$ and $3\to4$ raise a
right label, illustrating the opposite-parity case of
\eqref{eq:positive-endpoints}; nevertheless the signed core moves down
by one. All six targets have atypicality two, and
\[
 c_{\OO}(L(f_0))\geq c_{\OO}(L(f_1))\geq\cdots
                    \geq c_{\OO}(L(f_5)).
\]
At stage $5$, the last even label $-2$ is pure. Deleting it gives
\[
 f^-=(1,0\mid0,1)\quad\text{in }\gl(2|2),
\]
which is even regular and hence sharp by Theorem~\ref{thm:regular-simple}.
Proposition~\ref{prop:deletion} lifts that sharpness to $f_5$ through the
highest-layer Ext isomorphism. The displayed inequalities then give
$c_{\OO}(L(f_0))\geq4$, and the general upper bound gives equality.
The comparison at the deletion step comes from the Levi Ext isomorphism,
not from translation.

\subsection{Termination and proof of the simple-module theorem}
\begin{proof}[Integral case of Theorem~\ref{thm:main}]
We first prove the complexity identities. The uniform coefficient bound is Theorem~\ref{thm:uniform-coefficient};
the pointwise column estimate will follow from the complexity equality.

For $k=0$, finite projective dimension gives $c_{\OO}(L(f))=0$.
Henceforth fix $k>0$ and induct on $s=s(f)$, allowing both parity ranks
to vary. If $s=0$, Corollary~\ref{cor:empty-core} applies.

Let $s>0$. Sort the rows and let $C$ be the lowest core value.
Repeatedly apply Lemma~\ref{lem:splitting} to the smallest repeated
pair label below $C$, sorting after each application. The nonnegative
integer $\Delta_{<C}$ decreases by one each time, so after finitely
many steps every pair below $C$ is distinct. All core labels and $k$
remain unchanged, and complexity has not increased.

\emph{After these splitting steps}, let $a$ be the smallest current
label and fix
\begin{equation}\label{eq:fixed-threshold}
 b=a-1.
\end{equation}
Let the core group at $C$ have sign $\epsilon\in\{1,-1\}$ and
absolute multiplicity $p>0$. Apply Lemma~\ref{lem:core-step}, sorting
after each application, until this group reaches $b$.
Its current value $c$ decreases by one at each step; its sign and
multiplicity $p$ remain unchanged. The number of steps is exactly
$C-b$, and every step uses a finite power $p$ of a translation functor.
The region below the new core value remains unchanged, so the next
step again has $h\in\{0,1\}$. Hence the hypothesis of Lemma~\ref{lem:core-step} persists.

The value $b$ is initially vacant and is untouched until the last step.
That last step therefore uses the $h=0$ row of the appropriate table.
If $\epsilon=1$, its endpoint has exactly $p$ left labels $b$ and
no right label $b$. If $\epsilon=-1$, it has exactly $p$ right labels
$b$ and no left label $b$. Every other label is strictly greater than
$b$. Thus the group at $b$ is pure.

For positive core, the last $p$ even positions now carry $b$.
Delete them successively by Proposition~\ref{prop:deletion}(1).
Each deletion leaves the active labels unchanged. For negative core,
the first $p$ odd positions carry $b$; use
Proposition~\ref{prop:deletion}(2) successively. After $j$ deletions,
the remaining labels of this group are $b-j$, and every other label
is strictly greater. The next deletion is therefore still a pure
first-odd deletion. The common shift therefore preserves the hypothesis for each deletion.

Each deletion lowers $m+n$ and $s$ by one and preserves $k$.
After all $p$ deletions the smaller-rank target has core size
$s-p<s$, so the induction hypothesis makes it sharp.
Proposition~\ref{prop:deletion} lifts sharpness back through the $p$
deletions. The extremal and star steps all had nonincreasing complexity
and preserved $k$, so their final lower bound $2k$ is also a lower
bound for the original target. Corollary~\ref{thm:simple-upper} supplies the reverse
inequality.

The induction uses three nonnegative integer parameters:
$\Delta_{<C}$ during splitting, $c-b$ during descent, and $s$ across
deletion stages. The threshold $b$ is fixed during each descent and
may change in the next stage.
Finally \cite[Proposition 7.13]{CS} and Corollary~\ref{thm:simple-upper} give
\[
 2k=c_{\OO}(L(f))
 \le k+c_{\mathfrak n}(L(f))\le2k,
\]
so $c_{\mathfrak n}(L(f))=k$.
\end{proof}

\begin{corollary}[Pointwise columns and exact addition]\label{cor:pointwise}
For every integral simple target of atypicality $k>0$,
\[
 a_\lambda(j)=\Theta_\lambda(j^{k-1}),\qquad
 c_{\OO}(L(\lambda))=k+c_{\mathfrak n}(L(\lambda))=2k.
\]
The pointwise bounds hold in every sufficiently large degree.
\end{corollary}
\begin{proof}
The complexity equality implies the full-escape condition by
Theorem~\ref{thm:full-escape}. The lower bound \eqref{eq:cone-lower}
holds in every sufficiently large degree, and
Corollary~\ref{thm:simple-upper} gives the matching upper bound.
Together with Theorem~\ref{thm:uniform-coefficient}, this completes the
integral case of Theorem~\ref{thm:main}.
\end{proof}

\subsection{Passage to arbitrary complex highest weights}\label{subsec:all-simple}
The integral case is complete. To pass to arbitrary weights, we first
use the convolution of the total simple-to-simple Ext sequences to
prove the complexity formula, then the convolution of fixed-target
standard-to-simple columns for the two additional estimates.
\begin{proof}[Proof of the general case]
For $m=n=0$ the assertion follows from semisimplicity. Otherwise the equivalence in Corollary~\ref{cor:nonintegral}
takes $M(\lambda)$ to an external product of integral standards.
Passing to their heads gives $L(\lambda)\mapsto\boxtimes_a L_a$.
Write $k_a$ for their atypicalities, so $k=\sum_a k_a$ by
\eqref{eq:atyp-additive}.

For $k_a>0$, Corollary~\ref{thm:simple-upper} gives
$p_j(L_a)=O((j+1)^{2k_a-1})$. By Corollary~\ref{cor:pointwise},
the cumulative standard-to-simple column grows at least as $T^{k_a}$.
Proposition~\ref{prop:synchronized} then gives
\[
 \sum_{j\in Q_N^*}p_j(L_a)\gg N^{2k_a-1}
\]
for every sufficiently large $N$. The width and offset of $Q_N^*$ are
fixed for this factor. Sum over $T/2\le N\le 3T/4$. All these windows
lie in $[0,T]$ for large $T$ and each degree occurs in at most
$|Q_N^*|$ windows. It follows that
$\sum_{j=0}^T p_j(L_a)\gg T^{2k_a}$.
For $k_a=0$, the simple has finite projective dimension.
Lemma~\ref{lem:tensor-verma} therefore applies with $d_a=2k_a$,
including typical and purely even factors. The block equivalence
preserves the total Ext sequence, hence $c_{\OO}(L(\lambda))=2k$.

The equivalence of Corollary~\ref{cor:nonintegral} preserves every
standard object in this block. Indeed, all weights of the block differ
by elements of the root lattice, so an interchange between distinct
residue classes is nonintegral throughout the block. Thus summing the
standard-to-simple K\"unneth identity over product standards gives
$a_\lambda=a_{\lambda_1}*\cdots*a_{\lambda_r}$.
A typical integral block has only finitely many highest weights
(the two residual multisets determine its row multisets), and each
of its Verma modules has finite projective dimension. Its column
therefore has finite support and constant term one.
For a positive-atypicality factor, Corollary~\ref{cor:pointwise}
bounds its column above and below in every sufficiently large degree
by positive multiples of $j^{k_a-1}$. For sequences of orders $j^{e_1}$ and $j^{e_2}$, with $e_1,e_2\ge0$, the convolution has order $j^{e_1+e_2+1}$. The upper bound uses all $j+1$ summands, and retaining $j/3\le i\le2j/3$ proves the lower bound.
Convolving successively, and using the degree-zero terms of the typical
factors, gives $a_\lambda(j)=\Theta_\lambda(j^{k-1})$ for $k>0$.
The weight-space identity \cite[(2.6)]{CS} gives
$c_{\mathfrak n}(L(\lambda))=k$.

Finally fix a source mapping to the product of weights $\kappa_a$.
By \eqref{eq:height-input}, the possible degrees in each factor lie
in an interval containing at most $1+A_a+L_a$ integers, with
$A_a=m_an_a$ and $L_a=\binom{m_a}{2}+\binom{n_a}{2}$.
Each entry is bounded by a target-dependent $C_a$ by
Theorem~\ref{thm:uniform-coefficient}, or by the finite typical block
estimate just given. Each coefficient of the product is therefore at
most $\prod_a\big[(1+A_a+L_a)C_a\big]$, independently of the source and the
total degree. Other blocks contribute zero.
\end{proof}

\section{Examples and scope}
To illustrate both the orbit coefficient and the terminal-window bounds
for a partially singular weight in $\gl(3|3)$, consider
\[
 f_d=(0,0,d\mid d,0,0),\qquad d\geq1.
\]
It is anti-dominant of atypicality three, with nine ordered tuples in its even Weyl orbit. The paired multiplicities are $m_0=2$, $m_d=1$, so the specialized quotient coefficient of Proposition~\ref{prop:multinomial} has absolute value $3$. The theorems give
\[
 c_{\OO}(M(f_d))=3,\qquad c_{\OO}(L(f_d))=6,
 \qquad c_{\mathfrak n}(L(f_d))=3.
\]
The coefficient compression has $t=0$, $B=d$, $S=d$ and $L=6$; its terminal labels lie in $[-3,d]$, with $|Q_{f_d}|\leq(d+4)^6$ and $J_{f_d}=d+15$. These bounds are independent of the original source and its gaps.

The estimates determine the growth orders, but not the general asymptotic
leading constants or individual Ext polynomials. The main theorems concern
the distinguished highest-weight structure; other Borels enter the proof
through relabelling and star operations.

\appendix
\section{An exact Ext family and its certificate}\label{sec:certificate}

Consider the family
\[
 f_{r,b}=(b,0^r\mid0,b),\qquad r\ge3,\quad b\ge1.
\]
Here $0^r$ denotes $r$ repetitions of the label zero. The target has
atypicality two and left core $0^{r-1}$. Its packed sources
have left multiset $\{0^{r-1},-2,-1\}$ and right multiset $\{-2,-1\}$.
There are $2r(r+1)$ distinct ordered sources, and the degree bound
in Corollary~\ref{cor:packed-test} is
\[
 J_*=b+4+\binom{r+1}{2}.
\]
Theorem~\ref{thm:main} gives sharp complexity throughout this family.
For $r=3,b=1$, we determine some individual Ext polynomials.

\begin{theorem}[Exact seed and its propagation]\label{thm:cone}
Let $f=f_{3,1}=(1,0,0,0\mid0,1)$ and denote by $s$ the ordered
source $(-2,0,0,-1\mid-2,-1)$. The exact finite calculation
described in this appendix gives
\[
 p_{(-2,0,0,-1\mid-2,-1),f}(q)=q^5.
\]
Consequently, for all integers $x<y<0$,
\begin{equation}\label{eq:exact-cone}
 p_{(x,0,0,y\mid x,y),f}(q)=q^{\,2-x-y}.
\end{equation}
In particular, for every integer $d\ge5$,
\[
 a_f(d)\ge \left\lfloor\frac{d-3}{2}\right\rfloor.
\]
Thus $c_{\mathfrak n}(L(f))=2$;
Theorem~\ref{thm:main} also gives $c_{\OO}(L(f))=4$.
\end{theorem}

The finite calculation supplies the seed; the family
\eqref{eq:exact-cone} then follows by translation. Neither is used in the
proofs of the main theorems.

Let $V$ be the natural $U_q(\mathfrak{sl}_\infty)$-module and $W$ its
dual. In the mixed tensor space $V^{\otimes m}\otimes W^{\otimes n}$,
write $v_s$ for the ordinary tensor monomial basis and $b_s$ for the
projective canonical basis. We use the convention
\[
 b_s=\sum_u D_{s,u}(q)v_u,\qquad
 v_s=\sum_f p_{s,f}(-q)b_f.
\]
Here $D_{s,u}$ is the coefficient of $v_u$ in the projective canonical
basis element $b_s$, in the convention of \cite[Section 3]{Survey}
(rather than the twisted tilting convention). Its labels differ from the
CS labels by a common translation by one, which merely renames the
Chevalley generators.

For a fixed target $f$, put $Q_{u,f}(q)=p_{u,f}(-q)$.
Triangular inversion gives the finite recurrence on the relevant interval
\begin{equation}\label{eq:inverse}
 Q_{f,f}=1,\qquad
 Q_{u,f}=-\sum_{\substack{v>u\\v\le f}}D_{u,v}Q_{v,f}.
\end{equation}
The order is the signed-prefix Bruhat order: $v\ge u$ means that for
every threshold $h$ and every prefix of the ordered tuple, the sum of
$\mathbf1_{\{\text{label}\ge h\}}$ on even positions minus that sum
on odd positions is at least the corresponding sum for $u$;
the complete signed sums agree.

\begin{proposition}[Finite calculation]\label{prop:finite}
For the source $s$ and target $f$ of Theorem~\ref{thm:cone}, the recurrence \eqref{eq:inverse} yields $Q_{s,f}=-q^5$.
\end{proposition}
\begin{proof}[Exact-computation certificate]
We compute the canonical rows by the algorithm of \cite[Section~3]{Survey}
over integer Laurent polynomials. The inverse uses 66 weights and 65
complete canonical rows, comprising 1814 row--monomial pairs. The rows
and inversion data are in \texttt{seed\_dag.reconstructed.json}.
A Python transcription of Brundan's
\href{https://pages.uoregon.edu/brundan/papers/supero.gap}{GAP program}
produces the rows, and the archived GAP comparison agrees term by term.
A second Python implementation starts the bumping procedure on the dual
side, computing divided powers by repeated Chevalley actions and exact
division by a quantum factorial. It uses no alphabet cutoff and yields
the same 65 rows.

The signed prefix sums of the endpoints agree at thresholds $-2$ and $2$,
and hence agree there for every weight of the interval. Successive prefix
differences put each intermediate label in $[-2,1]$. Enumeration of the
$4^6$ tuples gives exactly 66 interval weights. From the supplied canonical
rows a separate program, independent of the basis engine, constructs
and inverts the $66\times66$ triangular matrix by exact polynomial
elimination. It checks the signed-prefix order, block equality, diagonal
entries, closure and acyclicity of the recurrence, both matrix inverse
identities, and the entire target column. The canonical rows themselves
are identified by the algorithm and basis conventions above.

The nonzero summands in \eqref{eq:inverse} for $u=s$ are as follows;
all other summands vanish.
\begin{center}
\small
\begin{tabular}{llll}
\toprule
$v$ & $D_{s,v}$ & $Q_{v,f}$ & $-D_{s,v}Q_{v,f}$\\
\midrule
$(0,-1,0,0\mid-1,0)$ & $q^3$ & $q^2$ & $-q^5$\\
$(0,-1,0,-2\mid-2,-1)$ & $q^2$ & $-q^3$ & $q^5$\\
$(0,-2,0,-1\mid-2,-1)$ & $q$ & $q^4$ & $-q^5$\\
$(0,-2,0,0\mid-2,0)$ & $q^2$ & $-q^3$ & $q^5$\\
$(0,1,0,-1\mid-1,1)$ & $q^5$ & $q^2$ & $-q^7$\\
$(0,1,0,-2\mid-2,1)$ & $q^4$ & $-q^3$ & $q^7$\\
$(-1,0,0,0\mid-1,0)$ & $q^2$ & $-q^3$ & $q^5$\\
$(-1,0,0,-2\mid-2,-1)$ & $q$ & $q^4$ & $-q^5$\\
$(-2,0,0,0\mid-2,0)$ & $q$ & $q^4$ & $-q^5$\\
$(1,0,0,-1\mid-1,1)$ & $q^6$ & $-q$ & $q^7$\\
$(1,0,0,-2\mid-2,1)$ & $q^5$ & $q^2$ & $-q^7$\\
\bottomrule
\end{tabular}
\end{center}
The $q^7$ terms cancel and the $q^5$ terms sum to $-q^5$.
Substitution of $-q$ for $q$ gives the stated Ext polynomial $q^5$.

The interval nodes have labels in $[-2,1]$, while the complete
canonical rows include labels as high as $3$. All these terms are
retained in the certificate. For example, one may use
$I=[-2,2]$, hence $I_+=[-2,3]$, in the fixed-pair interface
of \cite[(2.10)]{CS}. This finite-alphabet choice is justified by that identity and the
finite-support and positivity argument for the canonical algorithm in
\cite[p.~13]{Survey}.
\end{proof}

The calculation first reproduces two calibration values for
$f_0=(0,0,1\mid0,1)$:
\[
 p_{(0,-1,-2\mid-2,-1),f_0}=q^3,\qquad
 p_{(-2,-1,0\mid-2,-1),f_0}=0.
\]
The seed is one of the 24 ordered packed sources for $f=f_{3,1}$. Its degree is permitted by the packed-source window, since $5\leq J_*=11$.

The ancillary files contain the complete canonical rows and target column.
Running \texttt{python3 anc/reproduce.py} from the source directory
reconstructs the rows, computes the full inverse and checks the table
using the Python standard library.

\subsection{Low-label propagation}\label{sec:propagation}

All labels of $f$ are nonnegative. Lemma~\ref{lem:unary} therefore
allows a singleton source pair to move down through vacant negative
labels with only a degree shift in its Ext polynomial.

\begin{proof}[Proof of Theorem~\ref{thm:cone}]
Proposition~\ref{prop:finite} supplies the seed.
For $x<y<0$, first lower its pair at $-2$ to $x$, and then lower
its pair at $-1$ to $y$. Each step is the reverse of
Lemma~\ref{lem:unary}. The first path stays below $-1$.
On the second path the previously moved pair is at $x<y$,
and both core labels remain at zero. Thus every destination is vacant
at the time it is used. There are
\[
 (-2-x)+(-1-y)=-x-y-3
\]
unit moves. Multiplying the seed polynomial by the resulting power
of $q$ proves \eqref{eq:exact-cone}.

For degree $d\ge5$, the pairs in this family satisfy
$-x-y=d-2$. Writing $A=-y$ and $B=-x$ gives
$1\le A<B$ and $A+B=d-2$, with exactly
$\lfloor(d-3)/2\rfloor$ solutions. They are distinct ordered sources,
each contributing one. The claimed lower bound follows.
It gives $c_{\mathfrak n}\ge2$, while Corollary~\ref{thm:simple-upper} with $k=2$
gives the opposite bound. The categorical equality also follows from
Theorem~\ref{thm:main}.
\end{proof}

\section*{Funding and AI assistance}
The work was supported by the National Natural Science Foundation of China
(Grant No.\ 12301040) and the Nanhu Scholars Program of Xinyang Normal
University (Grant No.\ 2021030).

OpenAI ChatGPT was used to assist with drafting and editing, proof development
and review, source checks, code for exact computations, and document preparation.
Checks performed with AI assistance are diagnostic checks, not independent human
peer review or formal verification of the representation-theoretic arguments.
The exact finite calculation used in Appendix~\ref{sec:certificate} is supplied
with reproducible code and data. The author is responsible for verifying the
arguments, computations and references and for approving the final manuscript.

\end{document}